\documentclass[12pt]{amsart}

\usepackage{amsthm}
\usepackage{amsmath,amssymb}
\usepackage{comment}
\usepackage{tikz}
\usetikzlibrary{matrix, positioning}

\begin{document}

\newtheorem{theorem}{Theorem}
\newtheorem{proposition}[theorem]{Proposition}
\newtheorem{corollary}[theorem]{Corollary}
\newtheorem{lemma}[theorem]{Lemma}
\newtheorem{definition}[theorem]{Definition}
\newtheorem{conjecture}[theorem]{Conjecture}
\theoremstyle{definition}
\newtheorem{example}[theorem]{Example}
\newtheorem{remark}[theorem]{Remark}

\makeatletter
\theoremstyle{plain} 
\newtheorem*{rep@theorem}{\rep@title}
\newcommand{\newreptheorem}[2]{%
\newenvironment{rep#1}[1]{%
 \def\rep@title{#2 \ref{##1}}%
 \begin{rep@theorem}}%
 {\end{rep@theorem}}}
\makeatother

\makeatletter
\newreptheorem{theorem}{Theorem}
\makeatother

\newcommand\Z{{\mathbb Z}}
\newcommand\N{{\mathbb Z}_{>0}}
\newcommand\K{{\mathbb K}}
\newcommand\R{{\mathbb R}}
\newcommand\C{{\mathbb C}}
\newcommand\A{{\mathcal A}}
\newcommand\D{{\mathcal D}}
\newcommand\LL{{\mathcal L}}
\newcommand\Der{\textup{Der\,}}
\newcommand\Hom{\textup{Hom}}
\newcommand\Span{\textup{Span}}
\newcommand\End{\textup{End}}
\newcommand\Soc{\textup{Soc}}
\newcommand\supp{\textup{supp\,}}
\newcommand\im{\textup{Im}\,}
\newcommand\wid{\textup{wd}}
\newcommand\bM{\overline{M}}
\newcommand\tM{\widetilde{M}}
\newcommand\tx{\widetilde{x}}

\title
[$AV$-envelopes of simple $\mathfrak{sl}_2$-modules]
{$AV$-envelopes of simple $\mathfrak{sl}_2$-modules}
\author{Yuly Billig}
\address{School of Mathematics and Statistics, Carleton University, Ottawa, Canada}
\email{billig@math.carleton.ca}
\author{Volodymyr Mazorchuk}
\address{Department of Mathematics, Uppsala University, Box. 480, SE-75106, Uppsala, Sweden}
\email{mazor@math.uu.se}
\let\thefootnote\relax

\begin{abstract}
We prove that every simple $\mathfrak{sl}_2$-module $M$ can be embedded in a simple 2-differentiable $AV$-module $\tM$ on a circle, that is, a module admitting compatible actions of the Lie algebra $V$ of vector fields on a circle and the commutative algebra $A$ of functions on a circle. We show that the $AV$-envelope $\tM$ has finite length when viewed as an $\mathfrak{sl}_2$-module, and the quotient $\tM / M$ is a finite direct sum of highest weight and lowest weight modules. We also investigate simplicity of tensor $\mathfrak{sl}_2$-modules with a connection. 
Finally, we introduce a mixed model realization of simple 2-differentiable $AV$-modules.
\end{abstract}

\maketitle

\section{Introduction}

The Lie algebra $\mathfrak{sl}_2$ is a prototypical Lie algebra on which much of Lie theory is modelled. It is the only simple Lie algebra for which we have a reasonably good understanding of its simple modules, due to the work of Richard Block \cite{B1, B2}.

The category of weight $\mathfrak{sl}_2$-modules is very well understood. This category includes both finite-dimensional modules and Verma modules. It is well known that every simple weight $\mathfrak{sl}_2$-module is a submodule of a so-called module of the intermediate series, and modules of the intermediate series admit an action of a much larger Lie algebra -- the Lie algebra $V$ of vector fields on a circle. In addition, modules of the intermediate series admit a compatible action of a commutative algebra $A$ of Laurent polynomials (regular functions on a circle). Thus, modules of the intermediate series are examples of $AV$-modules on a circle.

In this paper, we extend this result to all simple $\mathfrak{sl}_2$-modules, proving the following theorem:
\begin{reptheorem}{thm-n2}
Every simple $\mathfrak{sl}_2$-module $M$ may be embedded into a simple 2-differentiable $AV$-module $\tM$.
\end{reptheorem}

We call the module $\tM$ the {\em $AV$-envelope} of $M$.
For example, $AV$-en\-ve\-lo\-pes of Whittaker modules are certain tensor modules with a connection, see
Example \ref{whit}.

The category of $AV$-modules on algebraic varieties was studied in \cite{BFN, BNZ, BIN, BI1}. These modules were instrumental in the classification of simple weight modules for the Lie algebras of vector fields on a torus \cite{BF} and on an affine space \cite{GS, XL}. 
It turns out that it is easier to classify simple
weight $AV$-modules, and then derive the
classification of simple modules for the Lie algebra
of vector fields through a correspondence between
$V$-modules and $AV$-modules.

In every simple $\mathfrak{sl}_2$-module $M$, the Casimir element $C$ acts as some scalar $\chi \in \C$, which means that $M$ admits the action of the central quotient of the universal enveloping algebra $U_\chi = U(\mathfrak{sl}_2)/\left< C - \chi \right>$.   
Block's key idea was to consider a localization of $U_\chi$ with respect to $S = \C[e_0] \backslash \{ 0 \}$, where $e_0$ is a generator of the Cartan subalgebra of $\mathfrak{sl}_2$. Block showed that this localization is isomorphic to a localization $B$ of the algebra $R$ of skew Laurent polynomials. Then simple $\mathfrak{sl}_2$-modules are described as socles of simple $B$-modules.

Our approach to Block's construction is as follows. The Lie algebra $V$ of vector fields on a circle has a basis $\{ e_k = x^{k+1} \frac{d}{dx} \, | \, k \in \Z \}$ with the Lie bracket
\[
[e_k, e_m] = (m-k) e_{k+m}.
\]
The elements $e_k$, where $k = -1, 0, 1$, span $\mathfrak{sl}_2$, so any module for $V$ automatically becomes an $\mathfrak{sl}_2$-module. The category of $AV$-modules is controlled by the associative algebra $A \# U(V)$, see Section \ref{embedding} for details. Of particular imporatnce is the category 
of differentiable $AV$-modules. An $N$-differentiable $AV$-module $M$ is characterized by the identity 
\[
\sum_{k = 0}^N (-1)^k {N \choose k} f^{N-k} \# (f^k \mu) = 0 \ \text{ in } M,
\]
for all $f \in A, \mu \in V$. The subcategory of $N$-differentiable $AV$-modules is controlled by the quotient $A \# U(V) / J_N$, where $J_N$ is a two-sided ideal generated by the left-hand sides of the above identities. For $N=1$, $A \# U(V) / J_1$ is isomorphic to the algebra $D$ of differential operators on a given variety, so $1$-differentiable $AV$-modules are exactly $D$-modules. Over an $n$-dimensional torus, $A \# U(V) / J_2$ is isomorphic to a tensor product of the algebra of differential operators on a torus with $U(\mathfrak{gl}_n)$ \cite{BI1, BI2}.
In the case of a circle, this tells us that simple 2-differentiable $AV$-modules are just simple modules over the algebra $R$ 
\[
R = \mathop\oplus\limits_{n = 0}^\infty \C[x, x^{-1}] \, d^n, \ \text{ where } d = x \frac{d}{dx},
\]
of differential operators on a circle (also known as the algebra of skew Laurent polynomials) with an additional action of the identity element of $\mathfrak{gl}_1$ by some scalar $\alpha \in \C$. Any $R$-module becomes a 2-differentiable $AV$-module via the pullback of the map $\pi_\alpha: U(V) \rightarrow R$,
\[ 
\pi_\alpha (e_k) = x^k (d + k \alpha). 
\]  
This correspondence between $R \otimes U(\mathfrak{gl}_1)$-modules and 2-differentiable $AV$-modules on a circle is an instance of the Shen-Larsson functor \cite{Sh, La}.  

Block's algebra $B = S^{-1} U_\chi$ is isomorphic to the localization $S^{-1} R$ of the algebra of skew Laurent polynomials, where we identify $e_0$ with $d$. Block constructs a correspondence between simple $B$-modules and simple non-weight $\mathfrak{sl}_2$-modules. In this correspondence, the localization $S^{-1} M$ of a simple non-weight $\mathfrak{sl}_2$-module $M$ becomes a simple $B$-module.

Our idea is to approach this problem in two steps: (i) construct a correspondence between simple $\mathfrak{sl}_2$-modules and simple $R$-modules, and (ii) use a relationship between simple $R$-modules and simple $B$-modules. 

This approach has several advantages. The algebra $B$ has uncountable dimension, and every simple $B$-module, viewed as a module over $\mathfrak{sl}_2$ has infinite length. In contrast, we have 
\begin{reptheorem}{compseries}
Let $\tM$ be an $AV$-envelope of a simple $\mathfrak{sl}_2$-module $M$. Then

(i) Viewed as  an $\mathfrak{sl}_2$-module, $\tM$ has finite length.

(ii) Moreover, $\tM / M$ is a finite direct sum  of highest and lowest weight modules. 
\end{reptheorem}

Another potential advantage of using $R$-modules is that the algebra $R$ has an alternative Ore localization, $S_x^{-1} R$, where $S_x = \C[x, x^{-1}] \backslash \{ 0 \}$. This localization is more traditional in the theory of differential equations, and has somewhat better properties than the algebra $B$ with regard to factorization and irreducibility of elements.

The relationship between the $AV$-envelope $\tM$ and the tensor product $R \otimes_{U_\chi} M$ is surprisingly delicate.

\begin{reptheorem}{isotensor}
If $\alpha \not \in \frac{1}{2} \N$, then $R \otimes_{U_\chi} M \cong \tM$.
\end{reptheorem} 

In Example \ref{noiso}, we show that, for exceptional values of $\alpha$, the above isomorphism need not hold, and the natural surjection $R \otimes_{U_\chi} M \rightarrow \tM$ may have a non-trivial kernel.

In this paper we also investigate simplicity of tensor modules with a connection, viewed as $\mathfrak{sl}_2$-modules. We prove 
\begin{reptheorem}{simple}
Let $\alpha \neq 1 + n/2$, for all $n\in\Z_{\geq 0}$. Then every isotropic (see Definition \ref{tropic}) tensor module $T(\alpha, \beta(x))$ is irreducible as an $\mathfrak{sl}_2$-module.
\end{reptheorem}

For $\alpha = 1 + n/2$, tensor modules are exceptional:
\begin{reptheorem}{thm:thm31}
There exists a homomorphism of $\mathfrak{sl}_2$-modules
\[
\Phi_n: T(-n/2, \beta(x)) \rightarrow T(1 + n/2, \beta(x))
\]
whose image has finite codimension.
\end{reptheorem}

We also provide a complete classification of tensor $\mathfrak{sl}_2$-modules with a connection,
up to isomorphism.

Tensor modules are free modules over the algebra $\C[x, x^{-1}]$ of Laurent polynomials. Another class of $\mathfrak{sl}_2$-modules that was actively investigated in recent years is the family of $\mathfrak{sl}_2$-modules that are free as modules over $\C[d]$ (\cite{N1, BS, GNZ, GKM, MX}).

We introduce a mixed model realization, where 
\[
M = \C[x,x^{-1}] \otimes W \, \oplus \, \C[d] \otimes U, \ \ \dim W, \dim U < \infty,
\]
where $\C[x,x^{-1}]$ acts freely on the first part, and $\C[d]$ acts freely on the second part, and the actions are glued together with a hyperconnection (Theorem \ref{mixed-def}). We prove
\begin{reptheorem}{mixed-realization}
Every simple $R$-module admits a mixed model realization.
\end{reptheorem}

The structure of the paper is as follows. In Section \ref{Block} we recall the results of Block on simple $\mathfrak{sl}_2$-modules. In Section \ref{examples} we describe examples of simple $\mathfrak{sl}_2$-modules which were studied previously. In Section \ref{embedding} we prove that every simple $\mathfrak{sl}_2$-module has a simple $AV$-envelope. We study the structure of $AV$-envelopes in Section \ref{structure}. Section \ref{simplicity} is devoted to the questions of simplicity and isomorphisms of tensor modules with a connection. In the final Section \ref{mixed-model}, we introduce the mixed model realization for simple $R$-modules. 

\subsection*{Acknowledgements} This research was carried out during the visit of Y.~B. to Uppsala University. Y.~B. thanks Uppsala University for its hospitality and excellent working conditions. Y.~B. gratefully acknowledges support through a Discovery grant from the Natural Sciences and Engineering Research Council of Canada. V.~M. is partially supported by the Swedish Research Council.

\subsection*{AI disclosure} AI was used in a very minor way for literature search during the main part of this project. 
At the very last stage, a preliminary version of the paper was run through ChatGPT 6 Astra Pro. 
ChatGPT suggested several improvements, mainly stylystic but also mathematical. The most significant one
of those is Theorem~\ref{prop:reflection}.

\section{Block's description of simple modules for $\mathfrak{sl}_2$}
\label{Block}

We view $\mathfrak{sl}_2$ as a subalgebra of the Witt Lie algebra $V = \Der \C [x, x^{-1}]$. A basis in the Witt algebra is given by $e_k = x^{k+1} \frac{d}{dx}$ with the Lie bracket 
$[e_k, e_m] = (m-k) e_{m+k}$. Then the subalgebra spanned by $\{e_1, e_0, e_{-1}\}$ is isomorphic to $\mathfrak{sl}_2$ via the correspondence $h = 2e_0, e = e_1, f = -e_{-1}$.

We will denote the degree zero derivation $x \frac{d}{dx}$ by $d$. Then we have $e_1 = x d, e_0 = d, e_{-1} = x^{-1} d$. The Casimir element of $\mathfrak{sl}_2$ is 
\[ C = \frac{1}{2}(e_{-1} e_1 - 2e_0^2 + e_1 e_{-1}) =  e_1 e_{-1} +  e_0 - e_0^2. \]

A result of Dixmier \cite{Di} (see also \cite{Q}) implies that the Casimir element $C$ acts as a scalar on any simple $\mathfrak{sl}_2$-module $M$. If $C$ acts on $M$ as the scalar $\chi \in \C$ then  
$M$ admits the action of the quotient algebra
\[ U_\chi = U(\mathfrak{sl}_2)/\left< C - \chi \right>. \]

It follows from the relation $e_1 e_{-1} = \chi + e_0^2 - e_0$ that $U_\chi$ has a basis 
\begin{equation}
\label{basis}
\{e_0^n, \, e_1^m e_0^n, \, e_{-1}^m e_0^n  \, | \, n \geq 0, m \geq 1 \}.
\end{equation}

Richard Block gave in \cite{B1, B2} a  description of simple $\mathfrak{sl}_2$-modules,
albeit not very explicit one. We recall this description  below. Block's construction was 
extended to generalized Weyl algebras by Bavula 
\cite{Ba}.

Consider the $d$-torsion of a module:
\[ M_\text{d-tor} = \{ m \in M \, \big| \, f m = 0 \text{\ for some non-zero\,} f \in \C[d] \}.\]
It is easy to see that the $d$-torsion is a submodule, so, for a simple module, it is either $(0)$ or coincides with $M$. Simple modules with $d$-torsion are weight modules, and their description is elementary and well known, see \cite[Chapter~3]{Mabook}. 

Consider the localization $S^{-1} U_\chi$, where $S = \C[d] \backslash \{ 0 \}$.
Then $S^{-1} M$ is a module over $S^{-1} U_\chi$. If the module $M$ has no $d$-torsion, then 
the natural map $M \rightarrow S^{-1} M$ is injective.

Let $B$ be the algebra of skew Laurent polynomials with coefficients in $\C(d)$:
\[ B = \mathop\oplus_{n=-\infty}^{\infty} \C(d) x^n, \]
with the relations $f(d) x = x f(d+1)$, for $f \in \C(d)$. 
The algebra $B$ is $\Z$-graded by powers of $x$. We define the {\it width} for 
a non-zero element as the difference between the highest and the lowest powers of $x$ that occur. 
For example, a non-zero homogeneous element has width $0$. 
Width behaves additively under multiplication: $\wid(fg) = \wid(f) + \wid(g)$.

The algebras $S^{-1} U_\chi$ and $B$ are isomorphic (\cite{B2}, see also Section~\ref{embedding}). This allowed Block to construct a correspondence between simple $B$-modules 
and simple $\mathfrak{sl}_2$-modules with trivial $d$-torsion.

The algebra $B$ admits a non-commutative version of the Euclidean division algorithm. 
This implies that every left ideal of $B$ is principal. 
The maximal left ideals in $B$ are precisely those generated by irreducible elements 
(an element of width $\geq 1$ is irreducible if it is not a product of two elements,
each of strictly smaller width). Thus, every simple $B$-module is isomorphic to $B / Bf$, for some irreducible element $f \in B$.
If we denote by $v$ the generator $1 + Bf$ of the 
module $B / Bf$, then the left ideal $Bf$ is the annihilator of $v$.

Two irreducible elements $f_1, f_2 \in B$ are called equivalent if there exist elements $g_1 \not\in Bf_2, \, g_2 \not\in Bf_1$ such that $f_1 g_1 = g_2 f_2$. Two simple modules $B/Bf_1$ and $B/Bf_2$ are 
isomorphic if and only if $f_1$ and $f_2$ are equivalent. 
Indeed, the equivalence condition means that the 
non-zero vector $g_1 v_2$ is annihilated by $Bf_1$, which implies that $B/Bf_1$ is a submodule of $B/Bf_2$.

\begin{theorem}[\cite{Ba}, Lemma 3.4]
(a) There is a bijection between simple $U_\chi$-modules without $d$-torsion and simple $B$-modules.
This bijection is given by $M \mapsto S^{-1} M$, with the inverse map $B/Bf \mapsto \Soc_{U_\chi}(B/Bf)$.

(b) Every simple $U_\chi$-module with a trivial $d$-torsion is isomorphic to 
$U_\chi / (U_\chi \cap Bf)$ for some irreducible $f \in B$. 
\end{theorem}

Here, as usual, $\Soc_{U_\chi}(B/Bf)$ denotes the socle of $B/Bf$, considered
as an $\mathfrak{sl}_2$-module, see \cite[Chapter~6]{Mabook}.

\section{$\mathfrak{sl}_2$-modules which are free over $\C[d]$ and modules which are free over $\C[x, x^{-1}]$}
\label{examples}

\subsection{Whittaker modules.}\label{s3.1}
The first construction of simple non-weight $\mathfrak{sl}_2$-modules was given 
by Arnal and Pinczon \cite{AP} who introduced what later became known as 
Whittaker modules, see \cite{Ko}. A Whittaker module $M$ is characterized 
by a central character $\chi$ and a non-zero eigenvalue $\lambda$ of 
$e_{-1}$ on the generating vector: $e_{-1} m = \lambda m$. From the
relation $e_1 e_{-1} = \chi + e_0^2 - e_0$ we see that  $ \lambda e_1 m = (\chi + e_0^2 - e_0) m$, and $M \cong \C [e_0] m$. This module is simple since any proper quotient would be finite-dimensional, and in a finite-dimensional module $e_{-1}$ cannot have a non-zero eigenvalue.

\subsection{Modules of $\delta$-functions.}\label{s3.2}
Another family of $\mathfrak{sl}_2$-modules on which $e_0$ acts freely
is described as follows (cf., \cite{BMZ}, \cite{N1}). 
Fix $a \in \C^*$ and $b \in \C$.
Let $M = \C[d]$ with the action:
\begin{align}
\label{ndelta}
e_0 f(d) &= d \,f(d), \nonumber\\
e_1 f(d) &= a (d - b) f(d-1), \\
e_{-1} f(d) &= a^{-1} (d + b) f(d+1). \nonumber
\end{align}
Geometrically, for $b=1$, this is a module spanned by the $\delta$-function 
on $\mathbb{C}^*$ supported at a point $a$, together with all of its derivatives (see Example \ref{delta} for details). 
The Casimir element $C$ acts on $M$ by the scalar $\chi = b (1-b)$.
Such a module is isomorphic to a highest weight module with 
highest weight $\lambda(e_0) = -b$, twisted by an automorphism of $\mathfrak{sl}_2$ (see \cite{BMZ}). A systematic study of $\mathfrak{sl}_n$-modules with a free action of the Cartan subalgebra was initiated in \cite{N1}.

\subsection{Graded modules of rank 2.}
A family of simple $\mathfrak{sl}_2$-modules which are free of rank $2$ over $\C[d]$ and have central character $\chi$ was studied in \cite{BS}. These modules admit a $\Z_2 \times \Z_2$-grading, compatible with the Pauli grading on $\mathfrak{sl}_2$
(i.e., the degree of $e_1 + e_{-1}$ is $(1,0)$,  the degree of $e_1 - e_{-1}$ is $(0,1)$, and the degree of $e_0$ is $(1,1)$). The defining relation of $M$ is $(e_1 + e_{-1}) m = 0$, where $m$ is the generating vector of $M$. It is shown in \cite{BS} that 
\[
M = \C[d] m \, \oplus \, \C[d] (e_1 - e_{-1}) m.
\]  
If we write $\chi = \alpha (1 - \alpha)$, then the module $M$ is irreducible 
if and only if $\alpha\not\in\Z$, see \cite{BS}.

\subsection{Free modules of rank $n$.}
Suppose $M$ is an $\mathfrak{sl}_2$-module which is free of rank $n$ as a module over $\C[d]$. Write $M = \C[d] \otimes U$, with $\dim U = n$. 
Consider the action of $e_1$ and $e_{-1}$ on $U$:
\[
e_{\pm 1}: \, U \rightarrow \C[d] \otimes U.
\]
Denote by $E_{\pm} \in \C[d] \otimes \End_\C (U)$ the corresponding linear operators. These operators must satisfy the following relation, see \cite{GNZ}:
\[
E_-(d) E_+(d+1) - E_+(d) E_-(d-1) = 2 d \otimes \mathrm{Id}_U,
\]
The action of $e_{\pm 1}$ on $M$ can then be recovered from the formula
\[
e_{\pm 1} (f(d) \otimes u) = f(d \mp 1) E_{\pm} (1\otimes u), \ \ \text{for \ } u \in U.
\]

Simple $\Z_n$-graded free modules of rank $n$ were classified in \cite{MX}.

\subsection{Tensor modules on a circle with a flat connection.}
The following class of $\mathfrak{sl}_2$-modules was considered in \cite{BNZ}.
Let 
\begin{displaymath}
M = \C[x,x^{-1}] \otimes W,\text{ where } \dim W < \infty. 
\end{displaymath}
Fix $\alpha \in \C$ and $\beta(x) \in \C[x, x^{-1}] \otimes \End_\C(W)$. Then we have an action of $\mathfrak{sl}_2$ on $M$ given by:
\[
e_k (f(x) \otimes w) = x^{k+1} \frac{df}{dx}  \otimes w  + k \alpha x^k f(x) \otimes w 
+ x^k f(x) \beta(x) w 
\]
for $k = -1, 0, 1$,  $f \in \C[x,x^{-1}]$,  $w \in W$.
Geometrically, $\beta(x)$ is a flat connection on a vector bundle on a circle.

\section{Embedding of simple $\mathfrak{sl}_2$-modules into simple $AV$-modules on a circle}
\label{embedding}

It is well known that simple weight $\mathfrak{sl}_2$-modules can be realized as
submodules of the so-called modules of the intermediate series over the Witt 
Lie algebra $V = \Der \C [x, x^{-1}]$. In this section, we generalize 
this result to all simple $\mathfrak{sl}_2$-modules.

Let $A =  \C [x, x^{-1}]$ be the algebra of regular functions on a circle. Then $V$ is the Lie algebra of vector fields on a circle.

\begin{definition}
A vector space $M$ is called an $AV$-module provided that it has the structure
of an $A$-module and the structure of a $V$-module, with the two structures
compatible via the Leibniz rule:
\[ \mu (f m) = \mu(f) m + f (\mu m), \text{\ \ for \ } \mu\in V, f\in A, m \in M. \]
\end{definition}

Just as the universal enveloping algebra controls the representation theory of a Lie algebra, the category of $AV$-modules is controlled by the associative algebra $A \# U(V)$, which is the smash product of the Hopf algebra $U(V)$ with its module $A$. 

Let $u \mapsto \sum_i u^{(1)}_i \otimes u^{(2)}_i$ be the coproduct in $U(V)$
(we use Sweedler's notation). Then multiplication in $A \# U(V)$ is given by 
\[ (f \# u) (g \# v) =  \sum_i f u^{(1)}_i (g) \otimes u^{(2)}_i v. \]

\begin{definition}
An $AV$-module $M$ is called $N$-differentiable if, for all $f \in A, \mu \in V$, the elements
\begin{equation} 
\label{Ndiff}
\sum_{k = 0}^N (-1)^k {N \choose k} f^{N-k} \# (f^k \mu) 
\end{equation}
annihilate $M$.
\end{definition}

Let $J_N$ be the two-sided ideal generated by the 
elements of the form (\ref{Ndiff}) in $A \# U(V)$. We would like to describe the quotient $A \# U(V) / J_N$. This description involves two ingredients.

Let $R$ be the algebra of differential operators on a circle:
\[ R = \mathop\oplus_{n=-\infty}^{\infty} \C[d] x^n, \]
with the defining relation $d x = x (d+1)$.

The Lie algebra $\LL = \Der \C[X]$ has a natural $\Z$-grading by degree:
$$\LL = \LL_{-1} \oplus \LL_{0} \oplus \LL_1 \oplus \LL_2 \oplus \ldots.$$
Set $\LL_{\geq n} = \oplus_{k \geq n} \LL_k$.

\begin{theorem} 
[\cite{BI1}, see also \cite{BI2}]
\label{iso}
The algebra $A \# U(V) / J_N$ decomposes into a tensor product: 
$A \# U(V) / J_N\cong R \otimes_{\mathbb{C}} U(\LL_{\geq 0} / \LL_{\geq N-1})$. 
\end{theorem}

Consequently, we get that 1-differentiable $AV$-modules on a circle are just $R$-modules 
(a.k.a. $D$-modules on a circle), whereas 2-differentiable $AV$-modules on a circle are 
modules over $R \otimes U(\mathfrak{gl}_1)$.

This yields a description of simple 2-differentiable modules on a circle: each such module is a simple $R$-module, on which the identity matrix $I \in \mathfrak{gl}_1$ acts by a scalar $\alpha \in \C$.

This is a special case of the so-called 
Shen-Larsson functor (\cite{Sh}, \cite{La}), which associates to a pair $(P, W)$, where $P$ is a $D$-module on an $n$-dimensional torus and $W$ a $\mathfrak{gl}_n$-module, a module $P \otimes W$ for the Lie algebra of vector fields on an $n$-dimensional  torus.

For $N=2$, the isomorphism of Theorem \ref{iso} is given by the map
\begin{equation} 
\label{SL}
e_k \mapsto x^k d \otimes 1 + k x^k \otimes I. 
\end{equation}

The element $I$  acts as a scalar on any simple $R \otimes U(\mathfrak{gl}_1)$-module.
This gives a family of homomorphisms $\pi_\alpha: \, U(V) \rightarrow R$, for $\alpha \in \C$:
\[ \pi_a (e_k) = x^k (d + k\alpha), \ \ k \in \Z. \]

Every simple 2-differentiable $AV$-module is a simple $R$-module with the action of $V$ obtained through $\pi_\alpha$, for some $\alpha \in \C$. This also means that every $R$-module may be viewed as a 2-differentiable $AV$-module, with the action of $V$ given by $\pi_\alpha$.

Block constructs a correspondence between simple $\mathfrak{sl}_2$-modules and simple $B$-modules. Our idea is to split this into two separate steps: a correspondence between simple $B$-modules and simple $R$-modules, and a correspondence between simple $R$-modules and simple $\mathfrak{sl}_2$-modules. We are going to see that there are advantages to this approach.

\begin{lemma}
Let $M$ be an $R$-module, on which $I \in \mathfrak{gl}_1$ acts by a scalar $\alpha \in \C$. If we view $M$ as a $V$-module using the pull-back along (\ref{SL}) and then restrict the action to $\mathfrak{sl}_2 = \Span \{e_1, e_0, e_{-1}\}$, then the action of the Casimir element $C$ is given by the scalar $\chi = \alpha (1-\alpha)$.
\end{lemma}
\begin{proof}
We have
\begin{align*}
e_1 e_{-1} + e_0 - e_0^2 &= (xd + \alpha x)(x^{-1}d - \alpha x^{-1}) + d - d^2 \\
&= (d-1) d - \alpha (d-1) + \alpha d - \alpha^2 + d - d^2 = \alpha - \alpha^2.
\end{align*}
\end{proof}

\begin{lemma}
Let $\chi = \alpha (1-\alpha)$. The 
homomorphism $\pi_\alpha$ induces an embedding $U_\chi \hookrightarrow R$.
\end{lemma}
\begin{proof}
It is straightforward to see that the images of the elements \eqref{basis} are linearly independent in $R$.
\end{proof}

\begin{remark}
Unless $\chi = 1/4$, we get two different embeddings of $U_\chi$ into $R$, 
corresponding to the two roots of the equation $\alpha (1-\alpha) = \chi$.
\end{remark}

Let us describe a correspondence between simple $B$-modules and simple $R$-modules. 

\begin{definition}
Let $S$ be a subset of a ring $R$. A left ideal $J$ in $R$ is called $S$-saturated if, for all $s \in S \backslash \{ 0 \}$ and all $f \in R$, $s f \in J \implies f \in J$. 
\end{definition}

If $M$ is an $R$-module with zero $d$-torsion, then the annihilator of any element of $M$ is a $\C[d]$-saturated left ideal. A maximal left ideal in $R$ is $\C[d]$-saturated unless it contains a non-zero element of $\C[d]$.

\begin{proposition}
[\cite{Ho}, Propositions 10.18, 10.19]
\label{correspondence}
Let $B = S^{-1} R$ be an Ore localization of a ring $R$.
There is a bijective correspondence between left ideals $J_B$ of B and $S$-saturated left ideals $J_R$ of $R$, given by contraction $J_B \mapsto J_B \cap R$ and extension $J_R \mapsto S^{-1} J_R$.
\end{proposition}

By the previous proposition, every maximal left ideal in $R$ that has trivial intersection with $S$ extends to a maximal left ideal in $B$. In general, the contraction of a maximal ideal of $B$ need not be maximal in $R$, as it may be contained in a left ideal containing non-zero elements of $S$.  

In order to study maximal ideals in the algebra $R$ of differential operators on a circle, we can exploit the fact that it has two natural Ore localizations, one with respect to $S_d = \C[d] \backslash \{0\}$ and the second with respect to $S_x =  \C[x, x^{-1}] \backslash \{0\}$. The first localization yields Block's algebra $B$ that we discussed above, and the second localization produces algebra $B_x$ of differential operators with rational function coefficients. Algebra $B_x$ has been studied in the classical context of linear differential equations.

\begin{lemma}
\label{double}
If a left ideal $J$ in $R$ has non-trivial intersections with both $\C[d]$ and $\C[x,x^{-1}]$, then $J = R$.
\end{lemma}  
\begin{proof}
If $J$ contains non-zero elements of $\C[d]$ and $\C[x,x^{-1}]$, then using these elements as reduction rules, we can see that $J$ has finite codimension in $R$. The action of $R$ on $R/J$ gives a homomorphism of associative algebras $R \rightarrow \End_\C(R/J)$. Since $\End_\C(R/J)$ is finite-dimensional, this homomorphism must have a non-zero kernel, which is a two-sided ideal of $R$. But $R$ is a simple algebra, so the homomorphism must be zero and we get $R/J = (0)$.
\end{proof}

\begin{proposition}
\label{maxideal}
Let $J$ be a left ideal in $R$ with trivial intersections with both $\C[d]$ and $\C[x,x^{-1}]$.
Assume $J$ is saturated with respect to both $S_d$ and $S_x$. If $S_d^{-1} J$ is a maximal left ideal in $B$, and $S_x^{-1} J$ is a maximal left ideal in $B_x$, then $J$ is a maximal left ideal in $R$.
\end{proposition}
\begin{proof}
Let us prove the claim by contradiction. If $J$ is not maximal in $R$, it is properly contained in some proper left ideal $J^\prime$. It follows from Proposition \ref{correspondence} that $J^\prime$ must have non-trivial intersections with both $\C[d]$ and $\C[x,x^{-1}]$. But then, by Lemma \ref{double}, we have $J^\prime = R$, which is a contradiction.
\end{proof}

Maximal ideals in $B$ correspond to irreducible elements. The study of factorization in a localization of a Weyl algebra goes back to Frobenius \cite{Fr}. Landau \cite{Lan} and Loewy \cite{Lo1, Lo2} proved that factorization in this algebra is unique up to equivalence and permutation of factors. However, 
the equivalence problem for irreducible elements is still poorly understood.
The work of Landau and Loewy motivated Ore \cite{O1, O2} to develop the theory of Ore localization.
For a modern treatment of these questions, and their algorithmic aspects, see \cite{Ts1, Hoe, Ts2, Ts, Ho}, and references therein.

Note that the intersection with $R$ of a principal left ideal in $B$ need not be principal (but will be finitely generated). There is no analogue of Gauss' Theorem
(on irreducible polynomials over $\mathbb{Z}$ and $\mathbb{Q}$)
in this setting: an element irreducible in $R$ need not be irreducible in $B$, as can be seen from the following example:
\[x^2 - d(d+3) = (d+1)^{-1} (x-d)\left((d+2) x + (d+1)(d+3)\right).\]

Let us establish a relation between simple $\mathfrak{sl}_2$-modules and simple $AV$-modules on a circle.

\begin{theorem}\label{thm-n2}
Let $A = \C[x,x^{-1}]$ be the algebra of functions on a circle, and $V = \Der A$ be the Lie algebra of vector fields on a circle. View $\mathfrak{sl}_2$ as a subalgebra of $V$. Then every simple $\mathfrak{sl}_2$-module is an $\mathfrak{sl}_2$-submodule of a simple 2-differentiable $AV$-module.
\end{theorem}
\begin{proof}
For weight modules this result is well known and can be seen as follows: All simple weight $\mathfrak{sl}_2$-modules are submodules in tensor modules on a circle $T(\alpha, \beta)$ (modules of the intermediate series), where $\alpha, \beta \in \C$. A tensor module $T(\alpha, \beta)$ has $A$
as the underlying vector space with the regular action of $A$ and the following action of $V$:
\[ e_k x^m = (m + k\alpha + \beta) x^{m+k}. \] 
The tensor modules $T(\alpha, \beta)$ are simple $AV$-modules, for all $\alpha, \beta \in \C$. 

Simple weight $\mathfrak{sl}_2$-modules are (cf. \cite[Chapter~3]{Mabook}):
\hfill\break 
(i) the $n$-dimensional simple modules; 
\hfill\break
(ii) the highest weight modules $L_{high}(\lambda)$ with $\lambda(e_0) \not\in \frac{1}{2}\Z_{\geq 0}$; 
\hfill\break
(iii) the lowest weight modules $L_{low}(\lambda)$ with $\lambda(e_0) \not\in -\frac{1}{2}\Z_{\geq 0}$; 
\hfill\break
(iv) the tensor modules $T(\alpha, \beta)$ with $\beta\not\in \pm\alpha + \Z$. 

The tensor module $T(\alpha,\beta)$, where $\alpha = \beta = -(n-1)/2$, 
contains a simple $n$-dimensional $\mathfrak{sl}_2$-submodule. 
The highest weight module $L_{high}(\lambda)$ with $\lambda(e_0) \not\in \frac{1}{2}\Z_{\geq 0}$ 
is a submodule of $T(\alpha,\beta)$, where $\alpha = -\beta = -\lambda(e_0)$. 
The lowest weight module $L_{low}(\lambda)$ with $\lambda(e_0) \not\in -\frac{1}{2}\Z_{\geq 0}$ 
is a submodule of $T(\alpha,\beta)$, where $\alpha = \beta = \lambda(e_0)$. Modules of the intermediate series are automatically simple $AV$-modules.

Now assume that $M$ is a non-weight simple $\mathfrak{sl}_2$-module. Since any simple module with $\C[e_0]$-torsion is necessarily a weight module, we conclude that $M$ has zero $\C[e_0]$-torsion.
Let $\chi\in\C$ be the scalar by which the Casimir element acts on $M$. Then $M$ is a module over $U_\chi$. Take $\alpha\in\C$ satisfying $\alpha(1-\alpha) = \chi$
and consider the embedding $\pi_\alpha: U_\chi \rightarrow R$. Note that $\pi_\alpha(e_0) = d$. With a slight abuse of notation, we will identify $d$ with $e_0$. Set $S = \C[d] \backslash \{0\}$. We can easily see that the localization of $\pi_\alpha$, which is a map
$\tilde{\pi}_\alpha:S^{-1} U_\chi \rightarrow S^{-1} R = B$ is surjective, and hence an isomorphism. Indeed, we can express $x$ as $\pi_\alpha (e_1) (d + \alpha)^{-1}$ and $x^{-1} = \pi_\alpha (e_{-1}) (d - \alpha)^{-1}$, and $B$ is generated by $x, x^{-1}$ and $\C(d)$. 

Since $M$ has no $\C[e_0]$-torsion, we have an embedding $M \subset S^{-1} M$.
Via $\tilde{\pi}_\alpha$, the localization $S^{-1} M$ becomes a $B$-module. It is easy to see that $S^{-1} M$ is a simple $B$-module. Indeed, let us show that every non-zero vector in $S^{-1} M$ generates the whole module. By clearing denominators, any non-zero vector can be mapped to a non-zero
vector in $M$ by the action of a suitable element of $\C[d]$. Since $M$ is a simple $\mathfrak{sl}_2$-module, such a vector will generate the whole of $M$. Finally, applying the action of $S^{-1}$, we
recover the entire localization $S^{-1} M$.

\begin{definition}
Let $M$ be an $\mathfrak{sl}_2$-module without $d$-torsion and 
with central character $\chi = \alpha(1-\alpha)$. View $S^{-1} M$ as a $B$-module via the isomorphism $\tilde{\pi}_\alpha$. 
Define the $AV$-envelope $\tM$ of the $\mathfrak{sl}_2$-module $M$ as the 
$R$-submodule  generated by $M$ in the $B$-module $S^{-1} M$.
\end{definition}

\begin{lemma}\label{lnew-1}
The  $AV$-envelope $\tM$ of a simple $\mathfrak{sl}_2$-module $M$ is a simple $R$-module. 
\end{lemma}

\begin{proof}
By construction, $\tM$ contains $M$ as an $\mathfrak{sl}_2$-submodule.
Given any $0\neq v\in \tM$, there is $f(d)\in\mathbb{C}[d]$ such that 
$f(d)v\in M$. Since $M$ is a simple $\mathfrak{sl}_2$-module, it follows that
$Rv\supset M$ and therefore $Rv= \tM$ as $\tM=RM$ by definiton.
\end{proof}

The claim of Theorem~\ref{thm-n2} now follows from Lemma~\ref{lnew-1}.
\end{proof}

\begin{lemma}
Let $v$ be a non-zero vector in a simple $\mathfrak{sl}_2$-module $M$ without $d$-torsion. View $v$ as a vector in a $B$-module $S^{-1} M$ and let $J$ be the annihilator of this vector. Then $\tM \cong R / (R \cap J)$.   
\end{lemma}
\begin{proof}
As an $R$-module, $\tM$ is generated by the vector $v$ and its annihilator in $R$ is $R 
\cap J$.
\end{proof}

\begin{remark}
Unless $\chi = 1/4$, this construction actually gives two distinct embeddings of a simple non-weight $\mathfrak{sl}_2$-module into simple $AV$-modules.
\end{remark}

\begin{lemma}
\label{tautology}
Let $M$ be an $R$-module with zero $d$-torsion. 
View it as an $\mathfrak{sl}_2$-module via the pullback of $\pi_\alpha : \, U_\chi \rightarrow R$. Then $\tM = M$.
\end{lemma}
\begin{proof}
Denote by $\tx^{\pm 1}$ the action of $x^{\pm 1}$ on $\tM$. 
We need to show that $\tx^{\pm 1} = x^{\pm 1}$, when restricted to $M$. We have 
$\tx = e_1 (e_0 + \alpha)^{-1}$, but the $\mathfrak{sl}_2$-structure 
on $M$ is defined as $e_0 = d$ and $e_1 = x (d + \alpha)$. Thus $\tx = e_1 (e_0 + \alpha)^{-1} = x (d + \alpha)  (d + \alpha)^{-1} = x$. The computation for $\tx^{-1} = x^{-1}$ is analogous. 
\end{proof}

\begin{example}
\label{delta}
A systematic study of $\mathfrak{sl}_n$-modules which are free over the
Cartan subalgebra was initiated in \cite{N1}. 
Recall the following family of $\mathfrak{sl}_2$-modules 
which was already mentioned in Subsection~\ref{s3.2}. Let $M = \C[d]$ with the action:
\begin{align}
\label{sldelta}
e_0 f(d) &= d \,f(d), \nonumber\\
e_1 f(d) &= a (d - b) f(d-1), \\
e_{-1} f(d) &= a^{-1} (d + b) f(d+1). \nonumber
\end{align}
It turns out that $M$ itself admits an $AV$-module structure (cf. Section~4 in \cite{BMZ}). This module may be interpreted as the space spanned by the delta function $\delta_a$ supported at a point $a\in\C^*$ and its derivatives of all orders. A basis of $M$ is $\{d^n \delta_a \, | \, n \in\Z_{\geq 0} \}$. 
The action of the algebra $A$ is given by
\begin{align}
\label{xaction}
x f(d) \delta_a &= f(d-1) x \delta_a = a f(d-1) \delta_a, \\
x^{-1} f(d) \delta_a &= f(d+1) x^{-1} \delta_a = a^{-1} f(d+1) \delta_a. 
\nonumber
\end{align} 
Using the map $\pi_\alpha$ to embed $V$ into $R$, we get the following action of $V$ on $M$:
\begin{align}
\label{Vaction}
 e_k f(d) \delta_a &= x^k (d + k\alpha) f(d) \delta_a = 
(d + k\alpha - k) f(d -k) x^k \delta_a\\
&= a^k (d + k\alpha - k) f(d -k) \delta_a.
\nonumber
\end{align} 
We see that, for $b = 1 - \alpha$, the restriction of the  $AV$-action to 
$\mathfrak{sl}_2$ agrees with the above formulae. 

By Lemma \ref{tautology}, we have $\tM = M$.\hfill$\blacksquare$
\end{example}

\begin{example}
\label{whit}
Consider the Whittaker module $M$ with central character $\chi$ and generated by a vector $m$ with $e_{-1} m = \lambda m$, where  $\lambda \neq 0$ 
(see Subsection~\ref{s3.1} for details). 
Note that $M$ is free over $\C [e_0]$ and has no $\C [e_0]$-torsion. 

Fix $\alpha$ satisfying $\chi = \alpha (1-\alpha)$. 
In the $B$-module $S^{-1} M$, the vector $m$ is annihilated by $x^{-1} (d - \alpha) - \lambda$, and, equivalently, by $f = d - \alpha - \lambda x$.

In Section \ref{examples}, we saw an $AV$-module whose generator is annihilated by 
$f = d - \alpha - \lambda x$. If we set $\beta(x) = \lambda x + \alpha$, then in 
the tensor module $T(\alpha, \beta)$, the generator $1$ is annihilated precisely by $f$.
This is a simple $AV$-module which contains a Whittaker module $M$ as a simple $\mathfrak{sl}_2$-submodule. Inside $T(\alpha, \beta)$, the module $M$ is identified with $\C[e_0] 1$.
Since $e_0$ acts on $T(\alpha, \beta)$ as the element $x \frac{d}{dx} + \beta(x)$, we can see that $M \cong \C[x] \subset T(\alpha, \beta)$.

The action of $e_{-1}$ is given by 
\[
x^{-1} (x \frac{d}{dx} + \beta(x) - \alpha) = \frac{d}{dx} + \lambda,
\]
which indeed leaves $\C[x]$ invariant. In this example we have $M = \C[x]$ and $\tM = \C[x, x^{-1}]$. 

In the quotient $\tM / M = x^{-1}\C[x^{-1}]$, we have 
\begin{align*}
e_0 x^{-1} &= (x \frac{d}{dx} + \lambda x + \alpha) x^{-1}  = (\alpha - 1) x^{-1}  &\mod \C[x], \\
e_1 x^{-1} &= x (x \frac{d}{dx} + \lambda x + 2\alpha) x^{-1}  = 0  &\mod \C[x].
\end{align*}
Thus $\tM / M$ is a highest weight $\mathfrak{sl}_2$-module
of highest weight $\alpha-1$.\hfill$\blacksquare$
\end{example}

There is an alternative canonical way to construct an $R$-module from an $\mathfrak{sl}_2$-module. 
 Let $M$, $J$, $\chi$, and $\alpha$ be as above. Identify $U_\chi$ with 
 its image in $R$ under $\pi_\alpha$. Define
\[\bM = R \otimes_{U_\chi} M.\]  
Then $\bM$ is a 2-differentiable $AV$-module, and $M$ is isomorphic to 
the $\mathfrak{sl}_2$-submodule $1 \otimes M$ in $\bM$. Let us explore the relationship between $\tM$ and $\bM$. 

Start with the short exact sequence
\[ 0 \rightarrow U_\chi \cap J \rightarrow U_\chi \rightarrow M \rightarrow 0. \]
Next, take its tensor product with $R$ over $U_\chi$:
\[  R \otimes_{U_\chi} \left( U_\chi \cap J \right) \rightarrow R \otimes_{U_\chi} U_\chi \rightarrow R \otimes_{U_\chi} M \rightarrow 0. \]
Clearly, $R \otimes_{U_\chi} U_\chi = R$ and the image of $R \otimes_{U_\chi} \left( U_\chi \cap J \right)$ in $R$ is $R \left( U_\chi \cap J \right)$. This means that
\[ \bM \cong R / R \left( U_\chi \cap J \right). \]

\begin{lemma}
Let $\alpha \not \in \frac{1}{2} \N$.
Let $J$ be a left ideal in $B$. Identify $U_\chi$ with a subalgebra of $R$ via $\pi_\alpha$. Then 
\[ R \left( U_\chi \cap J \right) = R \cap J. \]
\end{lemma}
\begin{proof}
Obviously, $R \left( U_\chi \cap J \right) \subset R \cap J$. Let us show the reverse inclusion. Let $g \in R \cap J$. It is sufficient to show that $g \in R \left( U_\chi \cap Rg \right)$. Since $x$ is a unit in $R$, without loss of generality, we may assume that
\[ g = x^n a_n(d) +  x^{n-1} a_{n-1}(d) + \ldots + a_0(d).\]

Let $0 \leq r \leq n$. Consider
\begin{displaymath}
\left(\prod_{k=1}^{n-r} (d+\alpha-k)\right) \left(\prod_{k=1}^{r} (d-\alpha+k)\right) x^{-r} g.
\end{displaymath}
The element $x^{-r} g$ is a linear combination of powers of $x$
(where both positive and negative powers can occur) with
coefficients in $\mathbb{C}[d]$. We transform $x^i$, for $i>0$,
into $(x(d+\alpha))^i$, using the factors from the first group
(i.e., where we have $+\alpha$). We transform $x^{-i}$, for $i>0$,
into $(x^{-1}(d-\alpha))^i$, using the factors from the second group
(i.e., where we have $-\alpha$). This gives
\begin{align*}
&\left(\prod_{k=1}^{n-r} (d+\alpha-k)\right) \left(\prod_{k=1}^{r} (d-\alpha+k)\right) x^{-r} g \\
&= \left(\prod_{k=1}^{r} (d-\alpha+k)\right) \left( x(d+\alpha) \right)^{n-r} a_n(d) + \ldots 
\\
&+\left(\prod_{k=1}^{n-r} (d+\alpha-k)\right)  (d-\alpha+r) \left(x^{-1} (d - \alpha)\right)^{r-1} a_1(d) 
\\
&+ \left(\prod_{k=1}^{n-r} (d+\alpha-k) \right) \left(x^{-1} (d - \alpha)\right)^{r} a_0(d) 
\\
&= \left(\prod_{k=1}^{r} (d-\alpha+k)\right) e_1^{n-r} a_n(d) + \ldots
\\
&+\left( \prod_{k=1}^{n-r} (d+\alpha-k) \right) (d - \alpha + r) e_{-1}^{r-1} a_1(d) 
+ \left(\prod_{k=1}^{n-r} (d+\alpha-k) \right) e_{-1}^{r}a_0(d). 
\end{align*}
Thus $\left(\prod_{k=1}^{n-r} (d+\alpha-k)\right) \left(\prod_{k=1}^{r} (d-\alpha+k)\right) x^{-r} g \in  U_\chi \cap Rg$. 
Rewriting
\begin{align*} 
\left(\prod_{k=1}^{n-r} (d+\alpha-k)\right) &\left(\prod_{k=1}^{r} (d-\alpha+k)\right) x^{-r} g \\
&= x^{-r} \left(\prod_{k=1}^{n-r} (d+\alpha-k-r)\right) \left(\prod_{k=1}^{r} (d-\alpha+k-r)\right)  g,
\end{align*}
we see that for all $0 \leq r \leq n$,
\[
\left(\prod_{k=1}^{n-r} (d+\alpha-k-r)\right) \left(\prod_{k=1}^{r} (d-\alpha+k-r)\right)  g \in  R \left( U_\chi \cap Rg \right). \]

The factors in front of $g$ in the above expressions are polynomials in $\C[d]$ with roots in the set $\{ \alpha, \, 1 \pm \alpha, \, 2 \pm \alpha, \ldots, (n-1) \pm \alpha, \, n - \alpha \}$. Recalling that $\alpha \not \in \frac{1}{2} \N$, we can see that $\alpha$ is not a root of such a polynomial for $r=0$, moreover, $k \pm \alpha$ is not a root for $r = k$ (in the case $k\in\{ 1, \ldots, n-1\}$), and, finally
$n - \alpha$ is not a root for $r = n$. We conclude that these expressions do not have a common root, which means that their greatest common divisor is 1, and $g$ may be expressed as a combination of the above expressions with coefficients in $\C[d]$. 
This implies that $g \in  R \left( U_\chi \cap Rg \right)$, which concludes the proof of our lemma.
\end{proof}

As a corollary, we get the following result:
\begin{theorem}
\label{isotensor}
If $\alpha \not \in \frac{1}{2} \N$, then $R \otimes_{U_\chi} M  \cong \tM$.
\end{theorem}

Let us present an example indicating that the
restriction $\alpha \not \in \frac{1}{2} \N$ in this theorem is essential. 

\begin{example}
\label{noiso}
Set $\alpha = 1/2$ and consider the tensor $AV$-module $M = T(\alpha, \beta(x))$ with $\beta(x) = x$. We are going to see in Section \ref{simplicity} below that $M$ is simple as an $\mathfrak{sl}_2$-module. Since $M$ already admits the action of $R$, we get that $\tM = M$. 
Let us compute $\bM = R \otimes_{U_\chi} M$. Since $d \in R$ acts on $M$ as $e_0$, we see that, as a vector space, $\bM$ is spanned by $\{ x^k \otimes x^m \, | \, k, m \in \Z\}$. The relations coming from our tensor product are given by
\begin{align*}
x^k \pi_\alpha(e_1) \otimes x^m &= x^k \otimes e_1 x^m, \\
x^k \pi_\alpha(e_{-1}) \otimes x^m &= x^k \otimes e_{-1} x^m.
\end{align*}
The first relation becomes
\[ x^{k+1} \otimes (e_0 + 1/2) x^m = x^k \otimes x( x \frac{d}{dx} + 1/2 + \beta(x)) x^m,\]
which simplifies as 
\[
(m + 1/2) x^{k+1} \otimes x^m + x^{k+1} \otimes x^{m+1}
= (m + 1/2) x^k \otimes x^{m+1} +  x^k \otimes x^{m+2}.
\]
The second relation simplifies to 
\[
(m - 1/2) x^{k-1} \otimes x^m + x^{k-1} \otimes x^{m+1}
= (m - 1/2) x^k \otimes x^{m-1} +  x^k \otimes x^m.
\]
If we increase by 1 both $k$ and $m$, the second relation becomes identical to the first relation with the left and right-hand sides swapped. For this to happen, it was essential that $\alpha$ has the value $1/2$.

Set $s_{k,m} = x^{k+1} \otimes x^m - x^k \otimes x^{m+1}$.
Then all relations are given by
\[ 
(m + 1/2) s_{k,m} = - s_{k,m+1}.
\]
This means that every $s_{k,m}$ is a multiple of $s_{k, 0}$, which we will simply denote by $s_k$. Taking into account that
$x^k \otimes x^m - x^{k+m} \otimes 1$ is a sum of $s_{i,j}$,  we see that a basis of $\bM = R \otimes_{U_\chi} M$ is $\{ x^k \otimes 1, s_k \, | \, k \in\Z \}$.

The elements $\{ s_k \}$ form a submodule. This submodule is the kernel of 
the multiplication map $\bM \rightarrow \tM$ given by $x^k \otimes x^m \mapsto x^{k+m}$.
One can verify that
\[ 
e_n s_k = (k + n/2 + 1/2) s_{k+n},
\]
so this is a weight tensor module. The action on $x^k \otimes 1$ is given by
\[
e_n (x^k \otimes 1) = (k + n/2 + x) x^{k+n} \otimes 1 - s_{k+n},
\]
and we see that, as expected, $\tM$ is the quotient of $\bM$ by the 
submodule spanned by $\{ s_k \}$. 

We observe that $\bM \neq \tM$ in this example.\hfill$\blacksquare$
\end{example}

\section{Structure of $\tM$ as an $\mathfrak{sl}_2$-module}
\label{structure}

We begin with an observation:

\begin{proposition}
Let $M$ be a simple non-weight $\mathfrak{sl}_2$-module. Then 

(a) $M$ is a socle of $\tM$ as an $\mathfrak{sl}_2$-module.

(b) The quotient $\tM / M$ is a generalized weight module.
\end{proposition}
\begin{proof}
In fact, both claims even hold for the larger module $S^{-1} M$. For every vector $v \in S^{-1} M$, there exists a non-zero polynomial $g(d)$ such that $g(d) v \in M$. 
It follows that $M$ is contained in any non-zero submodule of $S^{-1} M$, which implies that $M$ is the socle of both $S^{-1} M$ and $\tM$.

Consequently, $S^{-1} M / M$ is torsion over $\C[d]$, which implies that
$\C[d] v$ is a finite-dimensional $d$-invariant subspace of $S^{-1} M / M$. 
Thus $v$ is a linear combination of generalized eigenvectors for $e_0$. 
\end{proof}

In fact, we can prove a stronger statement.

\begin{theorem}
\label{compseries}
As an $\mathfrak{sl}_2$-module, $\tM$ has finite length.
The quotient $\tM / M$ is a finite direct sum of:
\begin{itemize}
\item highest weight Verma modules with highest weight $\lambda_1 (e_0) = \alpha - 1$;
\item lowest weight Verma modules with the lowest weight $\lambda_2 (e_0) = 1 - \alpha$;
\item simple finite dimensional modules with highest weight $\lambda_1 (e_0) = \alpha - 1$, 
provided that $\alpha\in 1+\frac{1}{2}\mathbb{Z}_{\geq 0}$.
\end{itemize}
\end{theorem}

To prove Theorem~\ref{compseries}, we need some auxiliary lemmata.

\begin{lemma}
\label{xpm} Let $m \in M$.

(i) If $m \in \im (d + \alpha) + \im (e_{-1})$, then $x m \in M$.  

(ii) If $m \in \im (d - \alpha) + \im (e_{1})$, then $x^{-1} m \in M$. 

\end{lemma}

\begin{proof}
Let $m \in \im (d + \alpha)+ \im (e_{-1})$, say  
$m = (d + \alpha) m^\prime + e_{-1} m^{\prime\prime}$, for some $m^\prime, m^{\prime\prime} \in M$. 
Then we have 
\[
x m = x (d + \alpha) m^\prime  + x x^{-1} (d - \alpha) m^{\prime\prime} = e_1 m^\prime  + (d - \alpha) m^{\prime\prime} \in M. 
\]
The proof for $x^{-1}$ is analogous.
\end{proof}

\begin{lemma}
\label{lowest}
Let $m \in M$ be such that $x m \not\in M$. Let $M^\prime$ be 
the $\mathfrak{sl}_2$-sub\-mo\-du\-le in $\tM$ generated by $xm$ and $M$. 
Then $M^\prime/M$ is a lowest weight module with lowest weight 
vector $xm + M$ of weight $1-\alpha$. 
\end{lemma}

\begin{proof}
We have
\begin{align*}
 e_{-1} xm &= x^{-1} (d - \alpha) x m = (d - \alpha + 1) m = 0 &\mod M, \\
 e_0 xm &= d x m = x (d + 1) m = (1 - \alpha) xm + x(d+\alpha) m&\\
&{\hskip 2.5cm} = (1 - \alpha) xm + e_1 m = (1 - \alpha) xm &\mod M.
\end{align*}
The claim follows.
\end{proof}

\begin{lemma}
\label{induction}
For all $k > 0$, the space $x^k M$ lies in the 
$\mathfrak{sl}_2$-submodule generated by $M$ and $xM$.
\end{lemma}

\begin{proof}
Let us prove the claim by induction on $k$. The base case $k=1$ is immediate.
We have
\[
e_1 x^k m = x (d+\alpha) x^k m = x^{k+1} (d+\alpha +k)m
= k x^{k+1} m + x^k e_1 m. 
\]
Thus 
\[ x^{k+1} m = \frac{1}{k} \left( e_1 x^k m - x^k e_1 m \right). \]
By the induction hypothesis, the right-hand side belongs to 
the $\mathfrak{sl}_2$-submodule generated by $M$ and $xM$. 
\end{proof}

Lemmata \ref{lowest} and \ref{induction} have analogous versions for $x^{-1}$. In the analogue of Lemma \ref{lowest}, we obtain a highest weight module with highest weight $\alpha - 1$.

We are now ready to prove Theorem \ref{compseries}.

\begin{proof}[Proof of Theorem \ref{compseries}]
Since $\tM = R M$, $\tM$ is a sum of subspaces $x^k M$, 
where $k \in \Z$.

By Theorem 4 in \cite{Ba}, the non-zero linear operators 
$e_1$, $e_{-1}$, $d + \alpha$ and $d - \alpha$ on $M$
have finite-dimensional cokernels. Together with Lemma \ref{xpm}, 
this implies that the spaces $(xM + M)/M$ and $(x^{-1}M + M)/M$   are finite-dimensional. Applying Lemmata \ref{lowest} and \ref{induction}, we get that 
$\tM/M$ is generated by a finite number of lowest weight vectors of weight $1-\alpha$ and a finite number of highest weight vectors of weight $\alpha - 1$. 
It follows that $\tM/M$ is a quotient of a direct sum of  finitely many copies of the lowest weight Verma module $M_{low}(1-\alpha)$ and a finite number of copies of the highest weight Verma module $M_{high}(\alpha-1)$. The only non-trivial quotient of a Verma $\mathfrak{sl}_2$-module is a simple
finite dimensional module and such non-trivial quotients exist only in the case
$\alpha\in 1+\frac{1}{2}\mathbb{Z}_{\geq 0}$.
The claim of the theorem follows.
\end{proof}

\section{Simplicity of tensor modules with a connection}
\label{simplicity}

In this section, we investigate the simplicity of tensor modules of the form
$T(\alpha, \beta(x))$  with a connection $\beta(x)$, viewed as 
$\mathfrak{sl}_2$-modules. 

Let $\beta(x) = \sum_{k=s_0}^{s_1} b_k x^k$ with $b_{s_0}, b_{s_1} \neq 0$.
The module $T(\alpha, \beta(x))$ is isomorphic to $\C[x, x^{-1}]$ as a vector space, with the action of $V$ given by:
\begin{equation}\label{eq:new.123}
e_n f(x) = x^n \left(x \frac{d}{dx} + n \alpha + \beta(x)\right) f(x). 
\end{equation}
Restricting to $n = -1, 0, 1$, we get the action of $\mathfrak{sl}_2$.

Recall that, when $\beta \in \C$, the module $T(\alpha, \beta)$ is a weight module of the intermediate series and is simple, as an $\mathfrak{sl}_2$-module, if and only if $\beta \not\in\pm\alpha + \Z$.
The tensor module $T(\alpha, \beta(x))$ is always simple as an $AV$-module, see \cite{BFN}.
The only source of reducibility of these modules, as $V$-modules,  is the de Rham map, see \cite{BNZ}:
\[ d_{dR}: \, T(0, \beta(x)) \rightarrow T(1, \beta(x)), \]
\[ d_{dR} (f(x)) = \left( x\frac{d}{dx} + \beta(x)\right) f(x). \]
This de Rham differential is a homomorphism of $V$-modules (but it does not commute with the action of $A$). Thus the kernel and image of $d_{dR}$ are $V$-submodules in 
$T(0, \beta(x))$ and $T(1, \beta(x))$, respectively. For the kernel to be non-zero, $\beta$ must be a constant in $\Z$. For the surjectivity of $d$, the element $\beta$ must be a constant not in $\Z$. When $\alpha \neq 0, 1$, the tensor module $T(\alpha, \beta(x))$ is simple as a $V$-module.

\begin{lemma}
\label{anis}
\noindent 
(a) If $\beta(x) \in \C[x]$ and $b_0 \in \alpha + \Z$, 
then $x^{\alpha - b_0} \C[x]$ is an $\mathfrak{sl}_2$-submodule 
of $T(\alpha, \beta(x))$.

\noindent
(b) If $\beta(x) \in \C[x^{-1}]$ and $b_0 \in -\alpha + \Z$, then $x^{-\alpha - b_0} \C[x^{-1}]$ is an $\mathfrak{sl}_2$-submodule of $T(\alpha, \beta(x))$.
\end{lemma}
\begin{proof}
For part (a), it suffices to check that $e_{-1} x^{\alpha - b_0}$ belongs to 
the subspace $x^{\alpha - b_0} \C[x]$. This can be easily verified by a 
direct computation. Part (b) is analogous.
\end{proof}

The submodules appearing in the preceding lemma were investigated in \cite{GNZ}.
Lemma \ref{anis} motivates the following definition:

\begin{definition}
\label{tropic}
Let us call a module $T(\alpha, \beta(x))$ {\em anisotropic} if 

\noindent
(a) $\beta(x) \in \C[x]$ and $b_0 \in \alpha + \Z$, or

\noindent
(b) $\beta(x) \in \C[x^{-1}]$ and $b_0 \in -\alpha + \Z$. 

\noindent
Otherwise we will call $T(\alpha, \beta(x))$ {\em isotropic}.
\end{definition}

\begin{theorem}
\label{isotropic}
Every non-zero $\mathfrak{sl}_2$-submodule of an isotropic tensor module $T(\alpha, \beta(x))$ has finite codimension.
\end{theorem}
\begin{proof}
{\it Case 1:} $s_0 < 0$, $s_1 > 0$. 
Let $v = \sum_{k=p_0}^{p_1} a_k x^k$ with $a_{p_0}, a_{p_1} \neq 0$. Let $W$ be an $\mathfrak{sl}_2$-submodule of $T(\alpha, \beta(x))$ generated by $v$. It is sufficient to show that $W$ has finite codimension.

Let $s_{max} = \max\{ \left| s_0 \right|, \left| s_1 \right|  \}$. For $r \geq 0$, set 
\[ 
U_r = \Span \left\{ x^k \, | \, p_0 + r s_0 \leq k \leq p_1 + r s_1 \right\}.
\]
We claim that $W + U_{s_{max}} = T(\alpha, \beta(x))$, from which the theorem follows.  Let us prove, by induction on $r$, that we have 
$U_r \subset W + U_{s_{max}}$,
for all $r\geq 0$.
As the base case of our induction, we take the case $r = s_{max}$. 
Let us prove the induction step, assuming $r \geq s_{max}$.

Consider $e_0^{r-1} e_1 v \in W$. We can easily see that all monomials that appear in this vector belong to $U_r$, except for the monomial $x^{p_1 + rs_1 + 1}$ of highest degree, which appears with a non-zero coefficient $a_{p_1} b_{s_1}^r$. We conclude that $x^{p_1 + rs_1 + 1} \in W + U_{s_{max}}$. Next, consider $e_0^{r-2} e_1^2 v \in W$. We see that all monomials occurring in this vector are in $W + U_{s_{max}}$, except possibly for the monomial $x^{p_1 + rs_1 + 2}$ of highest degree, which occurs with a non-zero coefficient.
It follows that $x^{p_1 + rs_1 + 2} \in W + U_{s_{max}}$.
 Inductively considering vectors $e_0^{r-j} e_1^j v \in W$, for $j = 1, \ldots, s_1$,
we conclude that $x^{p_1 + rs_1 + j} \in W + U_{s_{max}}$, for all such $j$.

Likewise, by considering the vectors $e_0^{r-j} e_{-1}^j v \in W$, for $j = 1, \ldots, \left|s_0 \right|$,
we obtain that $x^{p_0 + rs_0 - j} \in W + U_{s_{max}}$. Combining these observations,  we obtain that $U_{r+1} \subset W + U_{s_{max}}$, which establishes the induction step.

{\it Case 2:} $s_0 \geq 0$, $s_1 > 0$, $b_0 \not \in \alpha + \Z$. 
The proof is similar to that of Case 1, but simpler. We set  
\[ 
U_r = \Span \left\{ x^k \, | \, p_0 \leq k \leq p_1 + r s_1 \right\}
\]
and we want to prove by induction on $r$ that $U_r \subset W + U_{s_1}$. 
For the induction step, by
considering the vectors $e_0^{r - j} e_1^j v$, $j = 1, \ldots, s_1$ and
arguing as above, we obtain
\[
\Span \left\{ x^k \, | \, k \geq p_0 \right\} \subset W + U_{s_1}.
\]

Next consider the sequence of vectors $e_{-1}^j v$, $j = 1, 2, \ldots$.
The monomial of lowest degree in $e_{-1}^j v$ is $x^{p_0 - j}$ and it occurs with the coefficient 
\[
a_{p_0} \prod_{p_0 - j < k \leq p_0} (k - \alpha + b_0). 
\]
Since $b_0 \not \in \alpha + \Z$, the coefficient is non-zero. This implies 
that $T(\alpha, \beta(x))$ belongs to $W + U_{s_1}$ and therefore
$W$ has finite codimension.

The case in which $\beta(x) \in \C[x^{-1}]$ is analogous.
In the remaining case $\beta(x) = b_0 \not \in \pm\alpha + \Z$, 
the corresponding module of the intermediate series is simple.
\end{proof}

\begin{theorem}
\label{simple}
Let $T(\alpha, \beta(x))$ be an isotropic tensor module such that $\alpha \neq 1 + n/2$, for all $n \in \Z_{\geq 0}$. Then $T(\alpha, \beta(x))$ is a simple $\mathfrak{sl}_2$-module.
\end{theorem}

Theorem \ref{simple} follows from Theorem \ref{isotropic}, combined with the next two lemmata.

\begin{lemma}
Let $M$ be an $\mathfrak{sl}_2$-module with $\im(e_0 + n/2) + \im e_1 = M$, 
for all $n \in \Z_{\geq 0}$. Then $M$ has no non-trivial finite-dimensional quotients.
\end{lemma}

\begin{proof}
Let us prove this by contradiction.
If $M$ has a non-zero finite-dimensional quotient, it has a simple $(n+1)$-dimensional quotient $L$, for some $n\in \Z_{\geq 0}$. The condition $\im(e_0 + n/2) + \im e_1 = L$ is inherited by the quotient. This is a contradiction since the lowest weight vector in a simple $(n+1)$-dimensional module does not belong to the space  $\im(e_0 + n/2) + \im e_1$.
\end{proof}

\begin{lemma}
Let $\alpha \neq 1 + n/2$, for all $n \in \Z_{\geq 0}$, 
and let $M = T(\alpha, \beta(x))$. Then, for all $n \in \Z_{\geq 0}$, we have
$\im(e_0 + n/2) + \im e_1 = M$.
\end{lemma}

\begin{proof}
Using \eqref{eq:new.123}, we compute:
\begin{align*}
e_1 x^{k-1} - &(e_0 + n/2) x^k\\
&=((k-1) + \alpha + \beta(x)) x^k - (k + n/2 + \beta(x)) x^k \\
&=(\alpha - 1 - n/2) x^k.
\end{align*}
Since $\alpha \neq 1 + n/2$, this implies
$x^k \in \im(e_0 + n/2) + \im e_1$, for all $k$. 
\end{proof}

The next result shows that the restriction $\alpha \neq 1 + n/2$ 
in Theorem~\ref{simple} is essential. For these exceptional values of $\alpha$, 
the tensor modules with non-constant $\beta(x)$ are not simple; in fact, they 
have non-trivial submodules of finite codimension.

\begin{theorem}\label{thm:thm31}
Let $n \in \Z_{\geq 0}$. 

(i) The map $\Phi_n: T(-n/2, \beta(x)) \rightarrow T(1 + n/2, \beta(x))$, given by
\begin{equation}
\label{map}
\Phi_n (f(x)) = \prod_{k=0}^n \left( x\frac{d}{dx} - \frac{n}{2} + k + \beta(x) \right) f(x)
\end{equation}
is a homomorphism of $\mathfrak{sl}_2$-modules.

(ii) The kernel of $\Phi_n$ is trivial unless $\beta$ is a constant in $n/2 + \Z$.

(iii) The cokernel of $\Phi_n$ is a direct sum of simple $(n+1)$-dimensional $\mathfrak{sl}_2$-modules with multiplicity $\max\{ s_1 - s_0, \, s_1, \, -s_0 \}$, unless $\beta$ is a constant. If $\beta$ is a constant in $n/2 + \Z$, the  cokernel of $\Phi_n$ is a simple $(n+1)$-dimensional $\mathfrak{sl}_2$-module.  If $\beta$ is a constant not in $n/2 + \Z$,
the map $\Phi_n$ is surjective.
\end{theorem}

\begin{remark}
(1) Note that the factors in (\ref{map}) all differ by a constant, and, for this reason, commute.

(2) The modules $T(-n/2, \beta(x))$ and $T(1 + n/2, \beta(x))$ have the same central character $\chi = -\frac{n}{2} \left( 1 + \frac{n}{2} \right)$, moreover, this central character coincides with the central character of 
a simple $(n+1)$-dimensional $\mathfrak{sl}_2$-module.

(3) Formula (\ref{map}) can be alternatively written as 
\[
\Phi_n (f(x)) = \prod_{k=0}^n \left( e_0 - \frac{n}{2} + k \right) f(x).
\]
Note that the element 
\begin{displaymath}
\prod_{k=0}^n \left( e_0 - \frac{n}{2} + k \right) 
\end{displaymath}
of the universal enveloping algebra of $\mathfrak{sl}_2$
annihilates the simple $(n+1)$-dimensional $\mathfrak{sl}_2$-module.
Note that the operator $e_0$ acts in the same way on the domain and the codomain
of $\Phi_n$, so there is no ambiguity in our formula.

(4) The operators $\Phi_n$ are related to the classical Bol operators, see \cite{BO}.
\end{remark}

\begin{proof}[Proof of Theorem~\ref{thm:thm31}.]
To prove that $\Phi_n$ is a homomorphism of $\mathfrak{sl}_2$-modules, we need to show that \[
\Phi_n(e_k f) = e_k \Phi_n(f), \text{\ for \ } k=-1,\, 0, \, 1.
\] 
Indeed, we have:
\begin{align*}
\Phi_n(e_0 f) =  \prod_{k=0}^n \left( x\frac{d}{dx} - \frac{n}{2} + k + \beta(x) \right) \circ \left( x\frac{d}{dx} + \beta(x) \right) f(x) \\
= \left( x\frac{d}{dx} + \beta(x) \right) \circ
\prod_{k=0}^n \left( x\frac{d}{dx} - \frac{n}{2} + k + \beta(x) \right) f
= e_0 \Phi_n (f).
\end{align*}
Here the factors commute since they all differ by a constant.
Next, we have:
\begin{align*}
\Phi_n(e_1 f) =  \prod_{k=0}^n \left( x\frac{d}{dx} - \frac{n}{2} + k + \beta(x) \right) \circ x \left( x\frac{d}{dx} - \frac{n}{2} + \beta(x) \right) f(x) \\
= x \prod_{k=0}^n \left( x\frac{d}{dx} + 1 - \frac{n}{2} + k + \beta(x) \right) \circ \left( x\frac{d}{dx} - \frac{n}{2} + \beta(x) \right) f(x) \\
= x \left( x\frac{d}{dx} + 1 + \frac{n}{2} + \beta(x) \right) \circ
\prod_{k=0}^n \left( x\frac{d}{dx} - \frac{n}{2} + k + \beta(x) \right) f
= e_1 \Phi_n (f).
\end{align*}
Similarly, we have:
\begin{align*}
\Phi_n(e_{-1} f) =  \prod_{k=0}^n \left( x\frac{d}{dx} - \frac{n}{2} + k + \beta(x) \right) \circ x^{-1} \left( x\frac{d}{dx} + \frac{n}{2} + \beta(x) \right) f(x) \\
= x^{-1} \prod_{k=0}^n \left( x\frac{d}{dx} - 1 - \frac{n}{2} + k + \beta(x) \right) \circ \left( x\frac{d}{dx} + \frac{n}{2} + \beta(x) \right) f(x) \\
= x^{-1} \left( x\frac{d}{dx} - 1 - \frac{n}{2} + \beta(x) \right) \circ
\prod_{k=0}^n \left( x\frac{d}{dx} - \frac{n}{2} + k + \beta(x) \right) f
= e_{-1} \Phi_n (f).
\end{align*}
This completes the proof of part (i).

For part (iii), the dimension of the cokernel of $\Phi_n$ may be computed 
using the following elementary lemma
(whose proof is left out as a linear algebra 
exercise), applied to $\left\{\Phi_n (x^m) \right\}$:

\begin{lemma}\label{lem:l34}
Let $\left\{ g_m \, | \, m\in\Z \right\} \subset \C[x,x^{-1}]$ satisfy 
$$\supp g_m \subset [a+m, b+m],$$
and there exists $m_0$ such that
for all $m\in \Z$ we have $b+m \in \supp g_m$, if $m \geq m_0$ and 
$a+m \in \supp g_m$, if $m < m_0$. Let $U = \Span \left\{ g_m \, | \, m\in\Z \right\}$. Then $U$ has codimension $b-a$ in $\C[x,x^{-1}]$. 
\end{lemma}

From the central character of $T(1 + n/2, \beta(x))$, we know that any 
finite-dimensional quotient of $T(1 + n/2, \beta(x))$ must be a direct 
sum of simple $(n+1)$-dimensional modules. We leave further details of the proof of parts (iii) and (ii) as an exercise for the reader. 
\end{proof}

We will also need the following corollary to Lemma~\ref{lem:l34}.

\begin{corollary}\label{cor:coker}
If $\beta(x)$ is not constant, then, for any $c\in\mathbb{C}$, the cokernel of 
$x\frac{d}{dx}  + \beta(x) + c $, considered as a linear operator on
$\mathbb{C}[x,x^{-1}]$, is non-zero.
\end{corollary}

\begin{proof}
Applying  $x\frac{d}{dx}  + \beta(x) + c $ to the standard monomial basis of 
$\mathbb{C}[x,x^{-1}]$, we get a collection of elements which satisfy the
conditions of Lemma~\ref{lem:l34}. Hence an application of Lemma~\ref{lem:l34}
implies the claim.
\end{proof}

\begin{theorem}
Two $\mathfrak{sl}_2$-modules $T(\alpha, \beta_1(x))$ and $T(\alpha, \beta_2(x))$ are isomorphic if and only if $\beta_1(x) - \beta_2(x) \in \Z$.
\end{theorem}
\begin{proof}
If $\beta_1(x) - \beta_2(x) = m \in \Z$, 
then the map $\varphi(x^k) = x^{k+m}$ from $T(\alpha, \beta_1(x))$
to $T(\alpha, \beta_2(x))$ is an
isomorphism. 

Let us prove the converse.  Assume that $T(\alpha, \beta_1(x))$ and 
\break
$T(\alpha, \beta_2(x))$ are isomorphic as $\mathfrak{sl}_2$-modules. 
By Lemma \ref{tautology}, the modules $T(\alpha, \beta_1(x))$ and 
$T(\alpha, \beta_2(x))$ are also isomorphic as $R$-modules.
In particular, isomorphism $\varphi: T(\alpha, \beta_1(x)) \rightarrow 
T(\alpha, \beta_2(x))$ is an isomorphism of free $A$-modules of rank 1, which must be given by multiplication by a unit: $\varphi (1) = c x^m$ for some $m \in \Z$, $c \in \C^*$. Then
\begin{align*}
\varphi(d \cdot 1) &= \beta_1(x) c x^m, \\
d \cdot \varphi(1) &= (m + \beta_2 (x)) c x^m.
\end{align*}
Since $\varphi$ commutes with the action of $d$, we get 
$\beta_1(x) - \beta_2(x) = m \in \Z$.    
\end{proof}

We can also compare $T(\alpha, \beta_1(x))$ and $T(1-\alpha, \beta_2(x))$ in the case
$\alpha\ne1/2$.

The proof of the following theorem is due to ChatGPT 6 Astra Pro; in the
original version of the paper this isomorphism problem was formulated as
an open question.

\begin{theorem}\label{prop:reflection}
Suppose $\alpha\ne1/2$ and $\beta_1$ is nonconstant. Then
\[
 T(\alpha,\beta_1)\not\cong T(1-\alpha,\beta_2)
\]
as $\mathfrak{sl}_2$-modules, for every $\beta_2$.
\end{theorem}

\begin{proof}
For simplicity, set $T_1:=T(\alpha,\beta_1)$ and $T_2:=T(1-\alpha,\beta_2)$.
Assume $\varphi:T_1\to T_2$ is an isomorphism 
and consider the operators 
\begin{displaymath}
D=e_0=x\frac{d}{dx}+\beta_1(x)\quad\text{ and }\quad X=\varphi^{-1}x\varphi 
\end{displaymath}
on $T_1$. Note that $X$ represents the transfer of the action of $x$ from
$T_2$ to $T_1$ via $\varphi$. As $[d,x]=x$ in $R$, we have the relation 
$[e_0,x]=x$ on $T_2$, which we pull back to $T_1$ as $[D,X]=X$.

Since $\varphi$ is a homomorphism of  $\mathfrak{sl}_2$-modules, equating the
action of $e_1$ on $T_1$ with the pullback, via $\varphi$, of the action of 
$e_1$ on $T_2$, we obtain $X(D+1-\alpha)=x(D+\alpha)$.
For $Y=x^{-1}X$, we thus have $[D,Y]=0$ and $Y(D+1-\alpha)=D+\alpha$.
Subtracting $D+1-\alpha$ yields
\begin{displaymath}
 (Y-I)(D+1-\alpha)=(D+1-\alpha)(Y-I)=(2\alpha-1)I.
\end{displaymath}
Since $2\alpha-1\ne0$, the operator $D+1-\alpha$ is bijective. At the same time, 
Corollary~\ref{cor:coker} says that the cokernel of $D+1-\alpha$ 
has positive dimension. This contradiction proves the assertion.
\end{proof}

This gives a complete isomorphism classification of the modules $T(\alpha,\beta)$:
\begin{enumerate}
\item For nonconstant connections, isomorphism holds exactly when $\alpha_1=\alpha_2$ and $\beta_1-\beta_2\in\Z$.
\item A constant-connection module is never isomorphic to a nonconstant-connection module.
\item For constant connections, it is well known that 
\begin{displaymath}
 T(\alpha,b_1)\cong T(1-\alpha,b_2)
 \quad\Longleftrightarrow\quad
 \begin{cases}
 b_1-b_2\in\Z,\\
 b_1\notin(\alpha+\Z)\cup(-\alpha+\Z).
 \end{cases}
\end{displaymath}
\end{enumerate}

\section{Mixed model}
\label{mixed-model}

Apart from weight modules, the two most studied classes of simple $\mathfrak{sl}_2$-modules are modules that are free over the Cartan subalgebra, and modules that are free over the algebra of Laurent polynomials. In this section, we would like to discuss a model for $\mathfrak{sl}_2$-modules and $AV$-modules that combines these two features.

We have the following theorem which we also use as a definition.

\begin{theorem}
\label{mixed-def}
A {\em mixed $R$-module} is a space
\begin{equation}\label{eq:mixed}
M = \C[x,x^{-1}] \otimes W \, \oplus \, \C[d] \otimes U, 
\end{equation}
where $W$ and $U$ are some finite-dimensional vector spaces, and the action of $x$ on $U$ and the action of $d$ on $W$ are given by the following pair of maps  which we call a hyperconnection:
\begin{align*}
\nabla_x : \, U \rightarrow U \oplus \C[x,x^{-1}] \otimes W, \\
\nabla_d : \, W \rightarrow U \oplus \C[x,x^{-1}] \otimes W,
\end{align*} 
where $proj_U \circ \nabla_x$ is an invertible operator on $U$. Any such hyperconnection defines a unique $R$-module structure on $M$.
\end{theorem}

We will call \eqref{eq:mixed} a {\em mixed model} of $M$.

\begin{proof}
Let us show that a hyperconnection induces a unique $R$-module structure on $M$.
Write $\nabla_x = A + B$, where 
\begin{displaymath}
A \in GL(U)\,\,\text{ and }\,\, B \in \C[x,x^{-1}] \otimes \Hom_\C(U, W). 
\end{displaymath}
Then it is easy to see that, in order for $x \cdot x^{-1} = 1$ to hold on $M$, the action of $x^{-1}$ on $U$ must be given by 
\begin{equation}
\label{xinv}
\nabla_{x^{-1}} = A^{-1} - x^{-1} B A^{-1}.
\end{equation}
Iterating, we see that, for $m > 0$, the action of $x^{\pm m}$ on $U$ must be given by
\begin{align*}
\nabla_{x^m} &= A^m  + \sum_{k = 0}^{m-1} x^k B A^{m-k-1}, \\
\nabla_{x^{-m}} &= A^{-m}  - \sum_{k = 1}^{m} x^{-k} B A^{-m+k-1}.
\end{align*}
Since $\C[x,x^{-1}]$ acts freely on $W$, and $\C[d]$ acts freely on $U$, we need to define the action of $d$ on $\C[x,x^{-1}] \otimes W$ and the action of $x^{\pm 1}$ on $\C[d] \otimes U$.

The action of $d$ on $\C[x,x^{-1}] \otimes W$ is defined inductively, for $m \geq 0$ and $w \in W$, as
\begin{equation}
\label{dW}
d \cdot x^{\pm (m+1)} \otimes w = \pm  x^{\pm (m+1)} \otimes w +  x^{\pm 1} \cdot d \cdot   x^{\pm m} \otimes w,
\end{equation}
with the base case given by $\nabla_d$. We can see that 
\[ 
d: \, \C[x,x^{-1}] \otimes W \rightarrow U \oplus \C[x,x^{-1}] \otimes W.
\]
Furtheremore, the action of $x^{\pm 1}$ on $U$ is defined in \eqref{xinv}
while $x^{\pm (m+1)}$ acts on the first component of $\C[x,x^{-1}] \otimes W$ by multiplication.

Finally, the action of $x^{\pm 1}$ on $\C[d] \otimes U$ is defined inductively, for
$m \geq 0$ and $u \in U$, as
\begin{equation}
\label{tU}
x^{\pm 1} \cdot d^{m+1} \otimes u = \mp  x^{\pm 1} \cdot d^m \otimes u +  d \cdot x^{\pm 1} \cdot   d^m \otimes u,
\end{equation}
and the base case given by $\nabla_{x^{\pm 1}}$.

It follows from (\ref{dW}) and (\ref{tU}) that the defining relation of $R$, namely, $d \cdot x^{\pm 1} - x^{\pm 1} \cdot d = \pm x^{\pm 1}$ is satisfied on both $\C[x,x^{-1}] \otimes W$ and $\C[d] \otimes U$.

Finally, it is easy to check that $x x^{-1} d^m \otimes u = d^m \otimes u$ by induction on $m$. The basis of induction follows from (\ref{xinv}), and for the induction step, assuming $x x^{-1} d^m \otimes u = d^m \otimes u$, we get
\[
x x^{-1} d^{m+1} \otimes u = x (d + 1) x^{-1} d^m \otimes u 
= d x x^{-1} d^m \otimes u  = d^{m+1} \otimes u .
\]
This completes the proof.
\end{proof}

Composition with the homomorphism $\pi_\alpha$ equips $M$ with
an $AV$-module  structure. By restriction, this defines on $M$
the structure of an $\mathfrak{sl}_2$-module.

Let us briefly discuss the $\C[x, x^{-1}]$-torsion of an $R$-module. For an $R$-module $M$, define its $x$-torsion as 
\[ 
M_{x-tor} = \left\{ m \in M \, | \, f(x) m = 0, \,\text{  for some non-zero  } f \in  
\C[x, x^{-1}] \right\}.
\]
It is easy to check that $M_{x-tor}$ is an $R$-submodule. Indeed, if we have $f(x) m = 0$,
then $f(x) x^k m = 0$ and $f^2 d m = d f^2 m - 2 d(f) f m = 0$.

\begin{theorem}
\label{mixed-realization}
Every simple $R$-module without $x$-torsion may be realized as a mixed module
$M = \C[x,x^{-1}] \otimes W \, \oplus \, \C[d] \otimes U$ with a hyperconnection.
\end{theorem}

\begin{proof}
Let $M$ be a simple $R$-module without $x$-torsion. Consider a non-zero vector $m \in M$ and its annihilator $J$, which is a maximal left ideal in $R$, so $M \cong R/J$.
We would like to construct a Gr\"obner basis of $J$.

For non-zero elements in $R$, we define the {\em $d$-degree} in the obvious way.
We have $\deg_d (fg) = \deg_d (f) + \deg_d(g)$.

Let $n$ be the smallest $d$-degree of a non-zero element in $J$. We can write such 
an element as 
\[
g = p_n (x) d^n + \ldots + p_1(x) d + p_0(x),
\]
with $p_i(x) \in \C[x,x^{-1}]$. We will call $p_n(x)$ the leading coefficient of $g$. Denote by $\ell (g)$ the width of its leading coefficient, $\ell(g) = \wid(p_n(x))$.

Among all elements of $J$ with $d$-degree $n$, choose an element $g_1$ 
whose leading coefficient has minimal width $\ell(g_1)$. For any element $f \in R$, we can subtract a multiple of $g_1$ such that either (i) the remainder has a lower $d$-degree than $g_1$ or (ii) the width of the leading coefficient in the remainder is smaller than $\ell_1 = \ell(g_1)$. We will call elements satisfying (i) or (ii) $g_1$-reduced. Set $n_1 = n$. Note that $n_1 \geq 1$ since $M$ has no $x$-torsion.

Next, let $n_2$ be the smallest $d$-degree of a non-zero $g_1$-reduced element in $J$ (if such an element exists), and let $g_2$ be such an element with the smallest possible width of the leading coefficient. Then we must have $n_2 > n_1$ and $\ell_2 = \ell(g_2) < \ell(g_1)$.

Then we consider non-zero elements in $J$ that are both $g_1$- and $g_2$-reduced. If such elements exist, then we set $n_3$ to be the smallest possible $d$-degree and choose $g_3$ as a reduced element of degree $n_3$ with the smallest possible width of the leading coefficient. We will have $n_3 > n_2$ and $\ell_3 = \ell(g_3) < \ell(g_2)$.

Since the width of the leading coefficient is a
non-negative integer, this process terminates and
yields a finite sequence $g_1, \ldots, g_r$ of elements with $d$-degrees
$0 < n_1 < \ldots < n_r$ and leading coefficient widths $\ell_1 > \ldots > \ell_r$. 

We claim that $\{g_1, \ldots, g_r\}$ is a Gr\"obner basis of the ideal $J$, i.e., (1) this is a set of generators of $J$ and (2) the following set of monomials, determined by the sequences $\{ n_i\}$ and $\{ \ell_i\}$, forms a basis of $M = R/J$:
\begin{equation}
\label{complement}
\left\{ x^j d^k \, | \ (k \geq n_i) \Rightarrow (0 \leq j < \ell_i), \text{ for all } i = 1, \ldots, r \right\}.
\end{equation}

Before proceeding with the proof, let us give an illustrative example. For this example, we will omit details of calculations and only indicate the methods being used.

\begin{example}

Consider $g_1 = (d^3 - 2d^2 - 2d + 1) x - (3d^3 + d^2 - 3d)$. The width of $g_1$ is 1, so $g_1$ is irreducible in $B$ and generates a maximal left ideal $J_B$. 
Let $J_R = J_B \cap R$. We would like to compute the generators of $J_R$. For this, we note that $J_R / R g_1$ is the $\C[d]$-torsion of $R / R g_1$. Since torsion has a spectral decomposition, we only need to find elements in $R / R g_1$ that are annihilated by a power of $d - \lambda$ for $\lambda \in \C$. For example, to find elements annihilated by $d - \lambda$, we need to solve the following equation with unknowns $p, q \in R$
\begin{equation}
\label{rightideal}
(d - \lambda) p = q g_1.
\end{equation}
This is equivalent to finding the kernel of the right multiplication by $g_1$ in the right $R$-module $R / (d-\lambda)R$. As a vector space, this right $R$-module is isomporphic to $\C[x,x^{-1}]$, so we may take $q \in \C[x,x^{-1}]$,
$q = \sum_{k = n_0}^{n_1} a_k x^k$ with $a_{n_0}, a_{n_1} \neq 0$. Writing
$g_1 = c_1(d) x + c_0(d)$, we get 
\[
(d - \lambda) p = c_1 (d - n_1) a_{n_1} x^{n_1 + 1} + \ldots + c_0 (d - n_0) a_{n_0} x^{n_0}.
\]
This implies that $\lambda - n_1$ is a root of $c_1(d)$ and $\lambda - n_0$ is a root of $c_0(d)$. Thus a necessary condition for $(d - \lambda)$-torsion to be non-trivial is
the existence of a root $\gamma \in \lambda + \Z$ of $c_0(d)$ with $\gamma - n$ being a root of $c_1(d)$ for some $n \in \Z_{\geq 0}$ ($n = \wid(q)$). From the roots of $c_1(d)$ and $c_0(d)$, we see that the only admissible pair of roots is $0$ for $c_0(d)$ and $-1$ for $c_1(d)$. Thus the $C[d]$-torsion of $R/ Rg_1$ may only be supported at an integer $\lambda$. Since multiplication of both sides of \eqref{rightideal}  
by $x^k$ on the left changes $\lambda$ by $k$, it is sufficient to consider $\lambda = 0$.

In the case $\lambda=0$, we can find that 
\begin{equation}
\label{g1g2}
(x+1) g_1 = d g_2,
\end{equation}
 where
\begin{align*}
g_2 &= (d^2 - 5d + 5) x^2 - 2 (d^2 - 3d + 3) x - (3d^2 + d - 3) \\
& = (x-3)(x+1) d^2 - (x-1)^2 d - (x+3)(x-1).
\end{align*}

Thus $g_2$ belongs to $B g_1 \cap R$. In a similar fashion one can check that 
$R / (R g_1 + R g_2)$ has trivial $\C[d]$-torsion, so $R g_1 + R g_2 = B g_1 \cap R = J_R$ and $J_R$ is $\C[d]$-saturated. Similarly, we can check that this ideal is also $\C[x, x^{-1}]$-saturated. 

Note that \eqref{g1g2} implies $g_1 \in B_x g_2 \cap R$, so $J_R$ extends to $B g_1$ after localization by $S_d$ and extends to $B_x g_2$ after localization by $S_x$.

In 1894, Beke \cite{Be} developed a method for finding a right factor of degree 1 of a given differential operator. Applying Beke's method (see Lemma 1.8 in \cite{CH}), one can check that $g_2$ is irreducible in $B_x$. By Proposition \ref{maxideal}, $J_R$ is a maximal ideal in $R$ and $\{ g_1, g_2 \}$ is its Gr\"obner basis.
\hfill $\blacksquare$
\end{example}

Figure~\ref{fig:figure1} illustrates the monomial basis of the quotient $R / J_R$.
The {\color{green}green} part represents the ideal $ J_R$. The 
{\color{red}red} part represents the summand $\mathbb{C}[x,x^{-1}]\otimes W$.
The  {\color{blue}blue} part represents the summand $\mathbb{C}[d]\otimes U$.
Our Gr\"obner basis can be seen as the two green thick corner points, they
are the vertices of the two green cones.

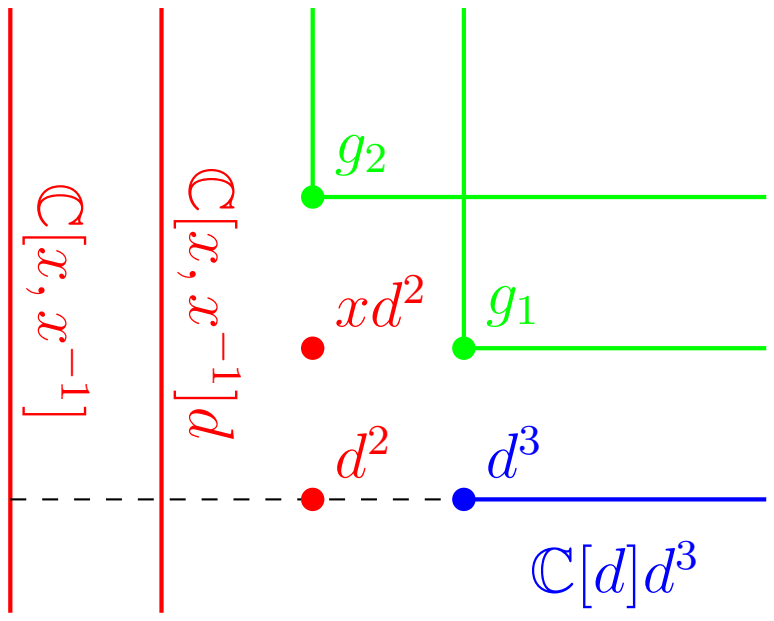
\begin{figure}[h]
\centering
\begin{tikzpicture}
\draw[red, thick] (0, -0.75) -- (0, 3.25);
\draw[red, thick] (1, -0.75) -- (1, 3.25);
\draw[green, thick] (2, 2) -- (2, 3.25);
\draw[green, thick] (2, 2) -- (5, 2);
\draw[green, thick] (3, 1) -- (3, 3.25);
\draw[green, thick] (3, 1) -- (5, 1);
\draw[black, dashed] (0, 0) -- (3, 0);
\draw[blue, thick] (3, 0) -- (5, 0);
\filldraw[green] (2,2) circle (2pt) node [anchor=south west] {$g_2$};
\filldraw[green] (3,1) circle (2pt) node [anchor=south west] {$g_1$};
\filldraw[red] (2,1) circle (2pt) node [anchor=south west] {$xd^2$};
\filldraw[red] (2,0) circle (2pt) node [anchor=south west] {$d^2$};
\filldraw[blue] (3,0) circle (2pt) node [anchor=south west] {$d^3$};
\node[blue] at (4, -0.5) {$\C[d] d^3$};
\node[red, rotate = -90] at (0.3, 1.3) {$\C[x, x^{-1}]$};
\node[red, rotate = -90] at (1.3, 1.3) {$\C[x, x^{-1}]d$};
\end{tikzpicture}
\caption{Basis of $R/J_R$}
\label{fig:figure1}
\end{figure}

Once our procedure for constructing the set $\{g_1, \ldots, g_r\}$ has terminated, every non-zero element of $J$ may be reduced using these elements. This means that $\{g_1, \ldots, g_r\}$ is a generating set of $J$ as a left ideal. 

Any non-trivial linear combination of the elements in (\ref{complement}) is reduced with respect to $g_1$, \ldots, $g_r$. We conclude that this set is linearly independent mod $J$. It is also easy to see that the span of (\ref{complement}) is a complement to $J$ in $R$. Thus (\ref{complement}) is a basis of $M = R/J$.

Now let us construct the decomposition $$M = \C[x,x^{-1}] \otimes W \, \oplus \, \C[d] \otimes U.$$

 Take $\{ x^j d^{\, n_r} m \, | \, 0 \leq j < \ell_r \}$ as a basis of $U$. Then the
elements of (\ref{complement}) with $k \geq n_r$ form a basis of $\C[d] \otimes U$.
The algebra $R$ is filtered by $d$-degree. Note that the $d$-degree of the reduction of an element $f \in R$ with respect to $g$ does not exceed $\deg_d (f)$. Since elements of $\C[x,x^{-1}]$ have zero $d$-degree, the span of the elements in (\ref{complement}) satisfying $k < n_r$ is a $\C[x,x^{-1}]$-submodule. This $\C[x,x^{-1}]$-submodule is generated by the set $\{ d^k \, | \, 0 \leq k < n_r \}$ and thus is finitely generated. Since $M$ has no $\C[x,x^{-1}]$-torsion, this is a free $\C[x,x^{-1}]$-module of finite rank, and, as a vector space, forms a complement to $\C[d] \otimes U$ in $M$. We conclude that $M$ has a decomposition 
\[
M = \C[x,x^{-1}] \otimes W \, \oplus \, \C[d] \otimes U.
\]

It remains to show that the action of $\C[x,x^{-1}]$ on $U$ and the action of $d$ on 
$\C[x,x^{-1}] \otimes W$ have values in $U \oplus \C[x,x^{-1}] \otimes W$.
Note that the subspace $U \oplus \C[x,x^{-1}] \otimes W$ is spanned by the elements of (\ref{complement}) of $d$-degree less than or equal to $n_r$. Since $U$ is spanned by monomials of $d$-degree $n_r$, and the $d$-degree does not increase after reduction, we get that 
\[ 
\C[x,x^{-1}] \, U \subset U \oplus \C[x,x^{-1}] \otimes W.
\]
Likewise, $\C[x,x^{-1}] \otimes W$ is spanned by the monomials in (\ref{complement}) of $d$-degree less than $n_r$. This implies
\[
d  \left( \C[x,x^{-1}] \otimes W \right) \subset U \oplus \C[x,x^{-1}] \otimes W.
\]
The claim of the theorem now follows.
\end{proof}

\begin{example}
Let us describe the structure of the $AV$-envelope $\tM$ for the graded module $M$ of rank 2 from \cite{BS} (see our Section \ref{examples}). Assume $\alpha \not\in \Z$, so that $M$ is a simple $\mathfrak{sl}_2$-module. 
The generating vector $m$ is annihilated by 
\[
e_1 + e_{-1} = x (d + \alpha) + x^{-1} (d - \alpha).
\]
Multiplying by $x$, we obtain an equivalent form of the annihilating element:
\[
g = x^2  (d + \alpha) + (d - \alpha) = (x^2 + 1) d + \alpha (x^2 - 1).
\]
Using the results of \cite{MX}, we can see that $g$ is irreducible in $B$ when 
$\alpha \not\in\Z$. Since the $d$-degree of $g$ is equal to $1$, the element $g$ is also irreducible in $B_x$. One can check that, when $\alpha \not\in \Z$, the left ideal $R g$ is saturated with respect to both $\C[d]$ and $\C[x, x^{-1}]$. By Proposition~\ref{maxideal}, $R g$ is a maximal left ideal in $R$ and $\{ g \}$ is its Gr\"obner basis.
The mixed model for $\tM$ is 
\[
\tM = \C [x, x^{-1}] m \, \oplus \, \C[d] \otimes U,
\]
where $U = \Span\{ dm, xdm \}$.
The hyperconnection is given by:
\begin{align*}
\nabla_d (m) &= dm, \\
\nabla_x (dm) &= xdm, \ \nabla_x (xdm) = -dm - \alpha (x^2 - 1) m.
\end{align*}
From the decomposition 
\[
M = \C[d] m \, \oplus \C[d] (e_1 - e_{-1}) m
\]
and the relation $e_1 m = -e_{-1}m$, we see that the subspaces $$\im(d\pm \alpha) + \im(e_{\mp 1})$$ have codimension 1 in $M$ with the span of $m$ providing a complement to each of these subspaces.
By Lemmata \ref{xpm} and \ref{lowest}, the quotient $\tM / M$ is generated by 
$x^{\pm 1} m$. Thus, $\tM /M$ is a direct sum of the lowest weight Verma module $M_{low}(1-\alpha)$, generated by $x m$, and a highest weight Verma module $M_{high}(\alpha-1)$, generated by $x^{-1} m$.
\hfill$\blacksquare$
\end{example}

Let us now describe simple $R$-modules with $x$-torsion, which, in some sense, complements Example~\ref{delta}.
In this way, we remove the restriction  in Theorem~\ref{mixed-realization} that $M$ no $x$-torsion.

\begin{theorem}
Let $M$ be a simple $R$-module with non-zero $x$-torsion. Then $M$ is the module of $\delta$-functions supported at some point $a \in\C^*$, namely,
\[ 
M = \C[d] \delta_a,
\]
with $\C[d]$ acting freely and 
\[ 
x^k f(d) \delta_a = a^k f(d - k) \delta_a.
\]
If we view the module of $\delta$-functions as an $\mathfrak{sl}_2$-module via the embedding $\pi_\alpha$, the action of $\mathfrak{sl}_2$ is given by (\ref{sldelta}) with $b = 1 - \alpha$.

As an $\mathfrak{sl}_2$-module, $M$ is isomorphic to a Verma module with highest weight $\lambda(e_0) = -b$, twisted by an automorphism of $\mathfrak{sl}_2$, so it is a weight module for a different Cartan subalgebra of $\mathfrak{sl}_2$.
\end{theorem}

\begin{proof}
Since the $x$-torsion of $M$ is an $R$-submodule and $M$ is simple, $M$ is entirely $x$-torsion. Suppose $f(x) \in \C[x,x^{-1}]$ is a non-zero polynomial of minimal width among
those annihilating a non-zero vector  $m \in M$. Let $a \in \C^*$ be one of the roots of $f$,
that is $f(x) = (x - a) g(x)$. Then $m_a = g(x) m$ is a non-zero vector in $M$, annihilated by $x - a$. 
Since $x^k m_a = a^k m_a$, for all $k \in \Z$, the $R$-submodule generated by $m_a$, which is $M$, is spanned by $\{ d^n m_a \, | \, n \geq 0 \}$. It is easy to check that, for $k \leq n$:
\[
(x-a)^n d^{\,k} m_a = 
\left\{
\begin{matrix}
n! \, (-a)^n \, m_a, &\text{ \ if \ } k = n; \\
0,  &\text{ \ if \ } k < n.
\end{matrix}
\right.
\]
This implies that the set $\{ d^{\,n} m_a \, | \, n \geq 0 \}$ is linearly independent, furthermore,
$M = \C[d] \otimes m_a$, and $M$ is a simple $R$-module. Formulas~\eqref{sldelta} are now easy to check. The description of $M$ as a twisted Verma module for $\mathfrak{sl}_2$ is given in Section 4 of \cite{BMZ}. 
\end{proof}

\end{document}